\pdfoutput=1
\documentclass[11pt,leqno]{article}

\usepackage{amsmath,amsthm,amssymb}
\usepackage{graphicx,subfigure,booktabs,enumerate,url}
\usepackage{mathabx,bm}
\usepackage{algorithm}
\usepackage[noend]{algpseudocode}
\usepackage{url}
\usepackage{enumitem}

\usepackage{geometry}
\theoremstyle{plain}
\newtheorem{thm}{Theorem}[section]
\newtheorem{prop}[thm]{Proposition}
\newtheorem{cor}[thm]{Corollary}
\newtheorem{lem}[thm]{Lemma}

\theoremstyle{remark}
\newtheorem{rem}[thm]{Remark}

\theoremstyle{definition}
\newtheorem{ex}[thm]{Example}
\newtheorem{defn}[thm]{Definition}

\makeatletter

\numberwithin{equation}{section}
\numberwithin{figure}{section}
\numberwithin{table}{section}

\algnewcommand\algorithmicto{\textbf{to}}
\algdef{SE}[FOR]{ForTo}{EndFor}[2]{%
  \algorithmicfor\ #1\ \algorithmicto\ #2\ \algorithmicdo
}{%
  \algorithmicend\ \algorithmicfor
}

\title{\Large\bf Duality and Well-Posedness for \\
       Path-Dependent Inverse Stochastic Control}
\author{Yumiharu Nakano\\[1em]
        \small{Department of Mathematical and Computing Science, School of Computing} \\
        \small{Institute of Science Tokyo} \\
        \small{W8-28, 2-12-1, Ookayama, Meguro-ku, Tokyo 152-8550, Japan} \\
		\small{e-mail: nakano@comp.isct.ac.jp}
}

\date{\today}

\begin{document}

\maketitle

\begin{abstract}
We develop a weak-formulation theory of inverse stochastic control for observed
state--control path laws.  A latent class of causal running and terminal costs
induces an integral probability metric on path measures, and the inverse value
equals a relaxed forward-control value with respect to this metric.  Convexity
of weak admissible laws removes the pointwise optimal-control existence
assumption used in the Markov strong formulation.  The principal genuinely
path-dependent specialization prescribes the law of a path functional and
yields a dual formula and a causal, generally non-Markov, feedback for the
associated Schr\"odinger bridge.  In a non-Gaussian path-average model we
simultaneously verify compactness, dual attainment, and feedback regularity,
and compute a finite exact-penalty multiplier.  We separately establish
inverse-minimizer existence, path-measure separation, and stability, including
a linear relaxation rate under finite dual attainment; classical
marginal-constrained dualities are retained only as consistency checks.
\begin{flushleft}
\end{flushleft}
\end{abstract}

%%%

\section{Introduction}\label{sec:1}

Inverse stochastic control seeks latent cost criteria that explain observed
state--control trajectories.  The variational framework of \cite{nak:2025}
minimizes their \emph{suboptimality gap}: the observed cost minus the optimal
forward-control value.  We write $V^*$ for the infimum of this gap over
candidate costs.  In that framework, the inverse value is expressed through
a forward-control problem under relaxed marginal constraints.  Its inducing IPM
acts on flows of state--control marginals, placing the theory alongside the
dynamic Schr\"odinger duality of Mikami and Thieullen \cite{mik-thi:2006} and
the controlled-transport duality of Tan and Touzi \cite{tan-tou:2013}.
A recent Galerkin specialization of the suboptimality gap estimates drift
potentials from discrete, possibly irregular observations and includes an
application to animal telemetry \cite{nak:2026galerkin}.

The present paper extends that framework from Markov costs and observations in
a strong formulation to causal path functionals and joint state--control path
laws in a weak formulation.  The weak formulation is not merely cosmetic: the
set of admissible joint laws is convex by enlargement of the probability
space.  Consequently, the concavelike and convexlike hypotheses in the
Sion-type argument hold without the pointwise optimal-control existence
assumption used in \cite{nak:2025}.  We obtain a causal path-space IPM duality
and separate sufficient conditions for inverse-minimizer existence,
path-measure separation, and stability of relaxed constraints.

The latent-cost-induced pseudometric becomes an IPM on path measures that is causal in the precise sense that its inducing running-cost tests are nonanticipative; it is not asserted to be a bicausal transport distance.
This IPM is parallel in structure to the adapted Wasserstein distances of \cite{pfl-pic:2012,las:2018,bbb:2020}, to signature-kernel maximum mean discrepancies \cite{che-obe:2022}, and to their higher-order filtration-sensitive extensions \cite{sal-lem:2023}.
The main result (Theorem~\ref{thm:duality} and Corollary~\ref{cor:lagrangian-duality}) expresses $V^*$ as the observed baseline cost minus the limit of relaxed forward-control values under causal-IPM-ball constraints.
Its principal new specialization is a class of \emph{conditional Schr\"odinger bridges with path-functional constraints} (Corollary~\ref{cor:path-schrodinger}).
Here the prescribed law is that of a path-statistic $F(X)$, such as the path-average, joint extremal statistics, or signature features.
These statistics are not reducible to the marginal-flow or finite-marginal-evaluation frameworks of \cite{nak:2025,mik-thi:2006,tan-tou:2013}.
For such bridges, the optimal control admits an explicit causal feedback representation through a path-functional Doob h-transform (Proposition~\ref{prop:path-feedback}).
This feedback reduces to a Markov feedback on an augmented state for path-functionals with finite-dimensional sufficient extension, and remains genuinely infinite-dimensional otherwise.
Proposition~\ref{prop:path-average-verification} then shows that this theory is
non-vacuous: for a non-Gaussian path-average target, compactness, dual
attainment, and feedback regularity hold simultaneously, with an explicit
finite exact-penalty multiplier.
In control applications, these constraints encode distributions of cumulative exposure or inventory, peak load or maximal deviation, and other trajectory-level safety or performance statistics that cannot be specified through one-time marginals alone.

\paragraph{Relation to the earlier framework.}
The contribution is not the suboptimality-gap principle itself, which was introduced in \cite{nak:2025}, but the following structural advances:
\begin{enumerate}[label=\emph{(\roman*)},leftmargin=2.5em]
\item the Markov strong formulation is replaced by a path-dependent weak formulation;
\item flows of state-control marginals are replaced by the joint law of the entire state-control trajectory;
\item convexity of weak admissible laws removes the pointwise optimal-control existence assumption used in \cite{nak:2025};
\item the resulting duality treats laws of genuinely path-dependent statistics
and yields a causal, generally non-Markov, bridge feedback, with all main
compactness and feedback hypotheses verified in a non-Gaussian model.
\end{enumerate}
The $C_b$ marginal specializations below are included to verify compatibility with \cite{nak:2025,mik-thi:2006,tan-tou:2013}, rather than as independent contributions.

The framework permits either compact or unbounded control sets.
In the latter case, we assume a quadratic-coercive running cost.
The framework does not require convexity of the cost in the control or Hamilton--Jacobi regularity.
It yields an exact variational identity for the zero-relaxation limit; passage to the hard constrained value is made under the explicit compactness condition (C1) below.

A further organizing theme is to distinguish the three ingredients normally associated with Hadamard well-posedness.
This theme originates in the earlier work \cite{nak:2023} of the author on parameter identifiability for inverse stochastic optimal controls.
\emph{Existence} of an inverse minimizer is given by Proposition~\ref{prop:existence-inverse}.
Characteristic tests provide uniqueness of the constrained path measure, but not by themselves uniqueness of the latent cost (Propositions~\ref{prop:identifiability} and \ref{prop:char-examples}).
Under an explicit equi-coercivity and closedness condition, stability is given by $\Gamma$-convergence and, under dual attainment, the linear bound $0\le J^*_0-J^*_\varepsilon\le\lambda^*\varepsilon$ (Propositions~\ref{prop:gamma-conv} and \ref{prop:rate}).

The remainder of the paper is organized as follows.
Section~\ref{sec:2} introduces the path-dependent weak formulation of the forward stochastic control problem, formulates the inverse problem, and establishes existence of minimizers.
Section~\ref{sec:3} introduces the causal path-space IPM and proves the main duality theorem and its Lagrangian-dual reformulation.
We then derive conditional recoveries of the Mikami--Thieullen and Tan--Touzi dualities, present the path-functional Schr\"odinger bridge application, and discuss existence, measure separation, and stability in \S\ref{subsec:wellposedness}.

\section{Weak formulation and existence}\label{sec:2}

\subsection{Path space and notation}\label{subsec:2.1}

Throughout the paper, $T>0$ is a fixed terminal time and $d, d_1, m$ are fixed positive integers.
For a Polish space $\mathcal{Y}$, we denote by $\mathcal{P}(\mathcal{Y})$ the set of all Borel probability measures on $\mathcal{Y}$, and by $C_b(\mathcal{Y})$ the space of bounded continuous real-valued functions on $\mathcal{Y}$.
For $\pi\in\mathcal{P}(\mathcal{Y})$ and a $\pi$-integrable Borel measurable $\varphi:\mathcal{Y}\to\mathbb{R}$, we use the pairing
\[
\langle \varphi, \pi\rangle = \int_{\mathcal{Y}} \varphi(y)\,\pi(dy).
\]
For a Borel measurable map $T:\mathcal{Y}\to\mathcal{Y}'$ between Polish spaces and $\pi\in\mathcal{P}(\mathcal{Y})$, we write $T_*\pi := \pi\circ T^{-1}\in\mathcal{P}(\mathcal{Y}')$ for the pushforward (image) measure of $\pi$ under $T$.

We denote by $\mathcal{X} = C([0,T];\mathbb{R}^d)$ the space of continuous paths from $[0,T]$ to $\mathbb{R}^d$, equipped with the uniform topology and the corresponding Borel $\sigma$-algebra.
For $\eta\in\mathcal{X}$, we write $\eta_t\in\mathbb{R}^d$ for its time-$t$ value and use the bracket-subscript notation $\eta_{[0,t]}\in\mathcal{X}$ for its restriction to $[0,t]$, identified with the stopped path $s\mapsto \eta_{s\wedge t}$.
We use the same convention for state processes $X$, so that $X_t$ denotes the time-$t$ value and $X_{[0,t]} := (X_{s\wedge t})_{s\in[0,T]}$ the stopped process.
We write $\|\eta\|_\infty := \sup_{0\le s\le T}|\eta_s|$ for the uniform norm on $\mathcal{X}$.

Let $U$ be a closed subset of $\mathbb{R}^{d_1}$ with $0\in U$.
We denote by $\mathbb{U}$ the closed subset of $L^2([0,T];\mathbb{R}^{d_1})$ consisting of equivalence classes of Borel maps with values in $U$ Lebesgue-a.e., equipped with the strong $L^2$ topology and its Borel $\sigma$-algebra.
The joint state-control path space is
\[
\mathcal{Z} = \mathcal{X}\times \mathbb{U},
\]
endowed with the product topology and the Borel $\sigma$-algebra.
For $(\eta, v)\in\mathcal{Z}$, we write $z = (\eta, v)$ and $z_{[0,t]} = (\eta_{[0,t]}, v_{[0,t]})$.
Here $v_{[0,t]}$ denotes the restriction of $v$ to $[0,t]$ extended by $0$ on $(t,T]$, by a slight abuse of the stopping notation.
On $\mathcal{Z}$ we denote by $X$ and $u$ the canonical coordinates, with $X_t(\eta,v)=\eta_t$ and $u(\eta,v)=v\in\mathbb U$.
Pointwise expressions involving $u_t$ are always understood for a jointly measurable representative and only under a Lebesgue-time integral; hence they do not depend on the representative of the $L^2$ equivalence class.
For $P\in\mathcal{P}(\mathcal{Z})$ we write $\tilde P_t := P\circ X_t^{-1}\in\mathcal{P}(\mathbb{R}^d)$ for the time-$t$ state marginal.
Processes carrying a superscript, such as $X^\nu$ below, instead denote the state of a specific weak admissible system $\nu$ on its own probability space.

A real-valued map $F$ on $[0,T]\times\mathcal{X}\times U$ is called \emph{progressively measurable} if it is Borel measurable and satisfies $F(t,\eta, u) = F(t, \eta_{[0,t]}, u)$ for all $(t,\eta,u)$.
The analogous notion on $[0,T]\times\mathcal{Z}$ requires $F(t, z) = F(t, z_{[0,t]})$ for all $(t, z)$.

\subsection{Coefficients and weak admissible systems}\label{subsec:2.2}

Let $b:[0,T]\times\mathcal{X}\times U\to\mathbb{R}^d$ and
$\sigma:[0,T]\times\mathcal{X}\times U\to\mathbb{R}^{d\times m}$ be
progressively measurable, componentwise.

We impose the following standard regularity assumption:

\begin{enumerate}
\item[(A1)] There exists a constant $C_0>0$ such that, for $\varphi = b, \sigma$,
\begin{align*}
|\varphi(t, \eta, u) - \varphi(t, \eta', u')| &\le C_0\big(\|\eta - \eta'\|_\infty + |u-u'|\big), \\
|\varphi(t, \mathbf{0}_{\mathcal{X}}, 0_U)| &\le C_0,
\end{align*}
for all $t\in[0,T]$, $\eta, \eta'\in\mathcal{X}$, and $u, u'\in U$.
Here $\mathbf{0}_{\mathcal{X}}$ denotes the constant zero path and $0_U \in U$ the origin.
\end{enumerate}

Let $\mu_0\in\mathcal{P}(\mathbb{R}^d)$ be a fixed initial distribution with
\begin{equation}
\label{eq:mu0-moment}
\int_{\mathbb{R}^d} |x|^2\, \mu_0(dx) < \infty.
\end{equation}

\begin{defn}[Weak admissible system]\label{defn:weak-system}
A \emph{weak admissible system} is a tuple
\[
\nu = (\Omega^\nu, \mathcal{F}^\nu, \{\mathcal{F}^\nu_t\}_{0\le t\le T}, \mathbb{P}^\nu, B^\nu, X^\nu, u^\nu)
\]
satisfying:
\begin{enumerate}
\item[(i)] $(\Omega^\nu, \mathcal{F}^\nu, \mathbb{P}^\nu)$ is a complete probability space and $\{\mathcal{F}^\nu_t\}_{0\le t\le T}$ is a right-continuous filtration with $\mathcal{F}^\nu_0$ containing all $\mathbb{P}^\nu$-null sets.
\item[(ii)] $B^\nu = \{B^\nu_t\}_{0\le t\le T}$ is an $m$-dimensional standard $\{\mathcal{F}^\nu_t\}$-Brownian motion.
\item[(iii)] $X^\nu = \{X^\nu_t\}_{0\le t\le T}$ is a continuous $\{\mathcal{F}^\nu_t\}$-adapted $\mathbb{R}^d$-valued process with $X^\nu_0\sim \mu_0$ under $\mathbb{P}^\nu$ and $X^\nu_0$ independent of $B^\nu$.
\item[(iv)] $u^\nu = \{u^\nu_t\}_{0\le t\le T}$ is a $U$-valued $\{\mathcal{F}^\nu_t\}$-progressively measurable process with $\mathbb{E}^{\mathbb{P}^\nu}\int_0^T |u^\nu_t|^2\, dt < \infty$.
\item[(v)] $X^\nu$ satisfies, $\mathbb{P}^\nu$-a.s.,
\[
X^\nu_t = X^\nu_0 + \int_0^t b(s, X^\nu_{[0,s]}, u^\nu_s)\, ds + \int_0^t \sigma(s, X^\nu_{[0,s]}, u^\nu_s)\, dB^\nu_s, \quad t\in[0,T].
\]
\end{enumerate}
We denote by $\mathcal{V}$ the class of all weak admissible systems.
For $\nu\in\mathcal{V}$, we write $P^\nu \in\mathcal{P}(\mathcal{Z})$ for the joint law of $(X^\nu, u^\nu)$ on $\mathcal{Z}$ under $\mathbb{P}^\nu$, and we call $P^\nu$ the \emph{path measure} associated with $\nu$.
We also denote by $\tilde{P}^\nu \in\mathcal{P}(\mathcal{X})$ the marginal of $P^\nu$ on $\mathcal{X}$, so that $\tilde{P}^\nu(A) = P^\nu(A\times \mathbb{U})$ for $A\in\mathcal{B}(\mathcal{X})$.
\end{defn}

We identify two weak admissible systems $\nu, \nu'\in\mathcal{V}$ with $P^\nu = P^{\nu'}$.
We write $\mathcal{Q} = \{P^\nu : \nu\in\mathcal{V}\}\subset \mathcal{P}(\mathcal{Z})$ for the set of admissible path measures.

We take the control $u^\nu$ to be a general progressively measurable (open-loop) process, defined on its own probability space, rather than a state-feedback functional $u^\nu_t = \mathbf{u}(t, X^\nu_{[0,t]})$.
The open-loop formulation makes the set $\mathcal{Q}$ of admissible path measures convex, since two systems can be mixed through an auxiliary randomization (Lemma~\ref{lem:Q-convex}), and this convexity is the structural input to the Sion-type duality of \S\ref{subsec:3.3}.
Under a state-feedback restriction the mixture of two systems is in general no longer a feedback control of the mixed state alone, so the convexity of $\mathcal{Q}$ would fail except in special cases such as control-affine coefficients with convex $U$.

Under (A1) and \eqref{eq:mu0-moment}, a standard Gronwall argument yields the moment estimate
\begin{equation}
\label{eq:moment-bound}
\mathbb{E}^{\mathbb{P}^\nu}\!\left[\|X^\nu\|_\infty^2\right] \le C_T\left(1 + \int|x|^2\,\mu_0(dx) + \mathbb{E}^{\mathbb{P}^\nu}\!\int_0^T |u^\nu_t|^2\, dt\right)
\end{equation}
for some constant $C_T = C_T(C_0, T)>0$, uniformly in $\nu\in\mathcal{V}$.

\subsection{Cost functions and the inverse problem}\label{subsec:2.3}

Let $\mathcal{D}$ be a class of pairs $(f,g)$ where $f$ is a real-valued progressively measurable functional on $[0,T]\times\mathcal{X}\times U$ and $g$ is a Borel measurable functional $g:\mathcal{X}\to\mathbb{R}$ with $g(\eta) = g(\eta_{[0,T]})$.

For $\nu\in\mathcal{V}$ and $(f,g)\in\mathcal{D}$, define the cost
\begin{equation}
\label{eq:2.2}
J(\nu; f,g) = \mathbb{E}^{\mathbb{P}^\nu}\!\left[\int_0^T f(t, X^\nu_{[0,t]}, u^\nu_t)\, dt + g(X^\nu_{[0,T]})\right],
\end{equation}
and the forward (path-dependent, weak) optimal control value
\begin{equation}
\label{eq:2.3}
J^*(f,g) = \inf_{\nu\in\mathcal{V}} J(\nu; f,g).
\end{equation}
To lighten notation, we suppress the arguments of the cost integrand.
Under $\mathbb{E}^{\mathbb{P}^\nu}$ we write $\int_0^T f\, dt + g$ for $\int_0^T f(t, X^\nu_{[0,t]}, u^\nu_t)\, dt + g(X^\nu_{[0,T]})$, so that $J(\nu; f,g) = \mathbb{E}^{\mathbb{P}^\nu}[\int_0^T f\, dt + g]$.
Under $\mathbb{E}^P$ for $P\in\mathcal{P}(\mathcal{Z})$, in particular $P = \mu$, the same shorthand denotes $\int_0^T f(t, X_{[0,t]}, u_t)\, dt + g(X_{[0,T]})$ for the canonical process $(X, u)$ of \S\ref{subsec:2.1}.
Since $J(\nu; f,g)$ depends on $\nu$ only through the joint law $P^\nu$, by a slight abuse of notation we also write $J(P; f, g) := \mathbb{E}^P[\int_0^T f\, dt + g]$ for $P\in\mathcal{P}(\mathcal{Z})$ on which the integral is finite.
Then $J(\nu; f, g) = J(P^\nu; f, g)$.

Suppose that an observation $\mu\in\mathcal{P}(\mathcal{Z})$ is given.
The observation $\mu$ represents the joint path-law of an observed state-control trajectory.
Following \cite{nak:2025}, we do not assume that $\mu = P^\nu$ for some $\nu\in\mathcal{V}$.
We write $\tilde{\mu}\in\mathcal{P}(\mathcal{X})$ for the marginal of $\mu$ on $\mathcal{X}$.

For $(f,g)\in\mathcal{D}$, define the suboptimality-gap functional
\begin{equation}
\label{eq:2.4}
V(f,g) = \mathbb{E}^\mu\!\left[\int_0^T f\, dt + g\right] - J^*(f,g),
\end{equation}
where $\mathbb{E}^\mu$ denotes integration against $\mu$ on $\mathcal{Z}$.
The inverse problem is
\begin{equation}
\label{eq:inverse-problem}
V^* = \inf_{(f,g)\in\mathcal{D}} V(f,g).
\end{equation}
The motivation is the same as in \cite{nak:2025}.
Whenever $\mu = P^\nu$ for some $\nu\in\mathcal{V}$, $V(f,g)\ge 0$ holds, and $V(f,g)=0$ if and only if $\nu$ is optimal for the forward problem with cost $(f,g)$.

We impose the following integrability and continuity conditions on $\mu$ and $\mathcal{D}$.

\begin{enumerate}
\item[(A2)] The observation $\mu\in\mathcal{P}(\mathcal{Z})$ satisfies
\[
\mathbb{E}^\mu\!\left[\|X\|_\infty^2 + \int_0^T |u_t|^2\, dt\right] < \infty.
\]
\item[(A3)] There exists $K>0$ such that for any $(f,g)\in\mathcal{D}$,
\[
|f(t,\eta, u)| + |g(\eta)| \le K\big(1 + \|\eta\|_\infty^2 + |u|^2\big), \quad t\in[0,T],\ \eta\in\mathcal{X},\ u\in U.
\]
\item[(A4)] $U$ is compact.
\end{enumerate}

Assumption (A4) is used only for the compact inverse-cost existence result below, just as in the compact-control existence part of \cite{nak:2025}.
The duality theorem in \S\ref{subsec:3.3} has a separate hypothesis set and allows unbounded controls and coercive base costs, including the Schr\"odinger cost.

For $(f,g)\in\mathcal{D}$, define $\Phi_{f,g}: [0,T]\times\mathcal{X}\times U\to\mathbb{R}^2$ by
\begin{equation}
\label{eq:2.6}
\Phi_{f,g}(t, \eta, u) := \big(f(t,\eta_{[0,t]}, u),\ g(\eta_{[0,T]})\big)^{\mathsf{T}}.
\end{equation}
Note that $\Phi_{f,g}$ takes its third argument $u$ pointwise in $U\subset\mathbb{R}^{d_1}$, not in the path-space $\mathbb{U}$.
For a weak admissible system $\nu$ with control process $u^\nu$, $\Phi_{f,g}(t, X^\nu, u^\nu_t)$ is the pointwise evaluation of $\Phi$ at the time-$t$ control value $u^\nu_t\in U$.

\begin{enumerate}
\item[(A5)] The class $\{\Phi_{f,g}: (f,g)\in\mathcal{D}\}$ is compact for the weighted norm
\[
 \|\Phi\|_{(2)}:=\sup_{(t,\eta,u)}
 \frac{|\Phi(t,\eta,u)|}{1+\|\eta\|_\infty^2+|u|^2}.
\]
\end{enumerate}
Equivalently, every sequence in the class has a subsequence converging in this norm to another element of the class.
For concrete parametric classes this follows, for example, from compactness of the parameter set and continuity of the parameter-to-cost map in $\|\cdot\|_{(2)}$.
This weighted compactness is the path-space counterpart of the compact cost class used in the existence theorem of \cite{nak:2025}; it is deliberately kept separate from the unbounded cone of dual test costs introduced in (B1) below.

\begin{ex}
Fix bounded Lipschitz functions $h_1, \ldots, h_m: \mathbb{R}^d\to\mathbb{R}$ and continuous bounded weights $w_1, \ldots, w_m: [0,T]\to\mathbb{R}$.
Define the path-integral feature map $\Psi:[0,T]\times\mathcal{X}\to\mathbb{R}^m$ by
\[
\Psi(t, \eta) := \left(\int_0^t w_i(s)\, h_i(\eta_s)\, ds\right)_{i=1}^m.
\]
Suppose each $(f,g)\in\mathcal{D}$ is a finite sum of Gaussian RBF kernels in these features,
\[
f(t, \eta, u) = \sum_{j=1}^N \gamma_j\, e^{-\alpha_j(|\Psi(t, \eta) - z_j|^2 + |u-u_j|^2)},
\quad
g(\eta) = \sum_{k=1}^M \beta_k\, e^{-\delta_k|\Psi(T, \eta) - z_k|^2},
\]
where the numbers of terms $N$ and $M$ are bounded by a fixed integer and the parameters $\gamma_j, \beta_k\in\mathbb{R}$, $\alpha_j, \delta_k>0$, $z_j, z_k\in\mathbb{R}^m$, $u_j\in U$ range over a fixed compact set, so that in particular $\alpha_j$ and $\delta_k$ are bounded below by a positive constant.
Each component $\Psi_i(t,\eta)$ is bounded by $\|w_i\|_\infty\|h_i\|_\infty T$ and Lipschitz in $\eta$ in the uniform topology,
$|\Psi_i(t,\eta) - \Psi_i(t,\eta')|\le \|w_i\|_\infty\,|h_i|_{\mathrm{Lip}} T\|\eta-\eta'\|_\infty$.
The map from the parameters to the bounded feature $\Phi_{f,g}$ is continuous in the uniform norm, so its compact parameter image is compact in $\|\cdot\|_{(2)}$.
Hence $\mathcal{D}$ satisfies (A3) and (A5).
\end{ex}

\begin{prop}\label{prop:existence-inverse}
Assume \emph{(A1)--(A5)}. Then there exists $(f^*, g^*)\in\mathcal{D}$ that attains $V^*$.
\end{prop}

\begin{proof}
Let $\{(f_n, g_n)\}_{n=1}^\infty\subset\mathcal{D}$ be a minimizing sequence, so that $V(f_n, g_n)\to V^*$ as $n\to\infty$.
By (A5), after passage to a subsequence there is $(f^*,g^*)\in\mathcal D$ such that
$\|\Phi_{f_n,g_n}-\Phi_{f^*,g^*}\|_{(2)}\to0$.
Because $U$ is compact, (A1), \eqref{eq:mu0-moment}, and \eqref{eq:moment-bound} give the uniform estimate
\[
 \sup_{\nu\in\mathcal V}\mathbb E^{\mathbb P^\nu}
 \left[1+\|X\|_\infty^2+\int_0^T|u_t|^2dt\right]<\infty.
\]
Consequently there is a constant $C<\infty$, independent of $\nu$, such that
\[
 |J(\nu;f_n-f^*,g_n-g^*)|
 \le C\|\Phi_{f_n,g_n}-\Phi_{f^*,g^*}\|_{(2)}.
\]
Taking the infimum over $\nu$ shows
$|J^*(f_n,g_n)-J^*(f^*,g^*)|\to0$.
The same weighted-norm estimate and (A2) give convergence of the observation terms.
Thus $V(f_n,g_n)\to V(f^*,g^*)$, and $(f^*,g^*)$ attains $V^*$.
\end{proof}

\begin{ex}[Identifiability and the role of path information]\label{ex:path-LQ}
This example shows that the path law identifies the latent cost, whereas the terminal state law does not.
Consider
\begin{equation}
\label{eq:LQ-dynamics}
dX^u_t = u_t\,dt + dB_t, \quad X_0 = 0,\quad t\in[0,1],
\end{equation}
with running cost $\tfrac12|u|^2$ and terminal costs
\[
\mathcal{D} = \Big\{\big(\frac12|u|^2,\, g_{a,b}\big) : (a,b)\in\Theta\Big\},\quad
g_{a,b}(\eta) = a\,\eta_1^2 + b\,\Big(\textstyle\int_0^1\eta_s\,ds\Big)^2,
\]
where $\Theta\subset[0,\infty)^2$ is compact.

Set $Y_t=\int_0^tX_s\,ds$.
The augmented state $(X,Y)$ gives a two-dimensional Markov LQ problem with optimal feedback
\begin{equation}
\label{eq:LQ-optimal}
u^*_t = -2\big[P_{11}(t)\,X^{u^*}_t + P_{12}(t)\,Y^{u^*}_t\big],
\end{equation}
where
\[
 \dot P=-PA-A^{\mathsf T}P+2PBB^{\mathsf T}P,\qquad
 A=\begin{pmatrix}0&0\\1&0\end{pmatrix},\quad B=\begin{pmatrix}1\\0\end{pmatrix},
 \quad P(1)=\operatorname{diag}(a,b)
\]
(cf.\ \cite[Chapter~6]{yon-zho:1999}).
Thus the feedback depends on the path through $Y_t$.

Suppose that $\mu$ is the optimal law of $(X,u)$ for $(a^*,b^*)\in\Theta$.
For any $(a,b)$ for which $\mu$ is optimal, write $P^{a,b}$ for the Riccati solution and set
$\xi^{a,b}(t)=P^{a,b}(t)(X_t,Y_t)^{\mathsf T}$ along the observed path.
Uniqueness of the LQ control gives $u_t=-2\xi^{a,b}_1(t)$, and It\^o's formula gives
\[
d\xi^{a,b}_1(t)=-\xi^{a,b}_2(t)\,dt+P^{a,b}_{11}(t)\,dB_t,\qquad
d\xi^{a,b}_2(t)=P^{a,b}_{12}(t)\,dB_t.
\]
If $V(\tfrac12|u|^2,g_{a,b})=0$, then $\mu$ is also optimal for $(a,b)$.
Uniqueness of the LQ control gives $\xi^{a,b}_1=\xi^{a^*,b^*}_1$.
Uniqueness of the semimartingale decomposition then gives
$P^{a,b}_{11}=P^{a^*,b^*}_{11}$ and $\xi^{a,b}_2=\xi^{a^*,b^*}_2$.
The second equation above yields $P^{a,b}_{12}=P^{a^*,b^*}_{12}$, and
$\dot P_{12}=-P_{22}+2P_{11}P_{12}$ yields
$P^{a,b}_{22}=P^{a^*,b^*}_{22}$.
Evaluating the terminal data gives $(a,b)=(a^*,b^*)$.
Thus $V^*=0$ has the unique minimizer $(a^*,b^*)$; this is the LQ version of the argument in \cite[Theorem~2.3]{nak:2023}.

Suppose that $\Theta$ contains $(2,0)$ and $(3/2,3)$.
Let $W$ be Wiener measure. The Gibbs variational formula and the Brownian
entropy representation \cite{fol:1988} give the optimal state-path law
$dQ^{a,b}/dW=Z_{a,b}^{-1}e^{-aX_1^2-bY_1^2}$, where $Z_{a,b}$ normalizes
the density. Under $W$, the covariance of $(X_1,Y_1)$ is
$\Sigma=\bigl(\begin{smallmatrix}1&1/2\\1/2&1/3\end{smallmatrix}\bigr)$, and
$c_t:=\operatorname{Cov}_W((X_1,Y_1)^{\mathsf T},X_t)=(t,t-t^2/2)^{\mathsf T}$.
With $D=\operatorname{diag}(2a,2b)$, the Gaussian covariance update gives
\[
\operatorname{Cov}_{Q^{a,b}}(X_s,X_t)
=\min(s,t)-c_s^{\mathsf T}(I+D\Sigma)^{-1}D c_t.
\]
In particular, both optimal laws have $X_1\sim N(0,1/5)$.
They differ at earlier times:
for $(a,b)=(2,0)$, $\operatorname{Var}(X_{1/2})=3/10$ and
$\operatorname{Cov}(X_{1/2},X_1)=1/10$, whereas for $(a,b)=(3/2,3)$
these quantities are $1/5$ and $1/20$, respectively.
Hence the joint path law separates the two costs, but the terminal marginal does not.
\end{ex}

\section{Path-space IPM and duality}\label{sec:3}

\subsection{Causal IPM induced by the cost class}\label{subsec:3.1}

We first impose a structural condition on $\mathcal{D}$.

\begin{enumerate}
\item[(B1)] For the duality part of the paper, the class $\mathcal{D}$ admits the representation
\[
\mathcal{D} = (f_0, g_0) + \bigcup_{\lambda>0} \lambda\,\tilde{\mathcal{D}}.
\]
Here $f_0$ is progressively measurable, bounded below, and satisfies
\[
 |f_0(t,\eta,u)|\le C\big(1+\|\eta\|_\infty^2+|u|^2\big)
\]
for some $C<\infty$.  We also assume $g_0\in C_b(\mathcal X)$.
The class
\[
\tilde{\Phi} := \{\Phi_{f,g}: (f,g)\in\tilde{\mathcal{D}}\}
\]
is non-empty, convex, symmetric at the origin, uniformly bounded in the sup norm, and compact in the compact-open topology of $C([0,T]\times\mathcal{X}\times U,\mathbb R^2)$.
\end{enumerate}

Symmetry at the origin in (B1) means that $\tilde\Phi = -\tilde\Phi$, so in particular $0\in\tilde\Phi$.
The hypothesis is the direct path-space analogue of (B1) in \cite{nak:2025}.
It is not imposed simultaneously with the compact inverse-class assumptions (A3)--(A5): the latter give existence for a bounded model class, whereas (B1) supplies all positive Lagrange-multiplier scales for the variational duality.

For $P, Q\in\mathcal{P}(\mathcal{Z})$, we define the \emph{causal IPM induced by $\tilde{\mathcal{D}}$} by
\begin{equation}
\label{eq:rho-IPM}
\rho(P, Q) = \sup_{(f,g)\in\tilde{\mathcal{D}}} \left\{\mathbb{E}^P\!\left[\int_0^T f\, dt + g\right] - \mathbb{E}^Q\!\left[\int_0^T f\, dt + g\right]\right\}.
\end{equation}
Under (B1), $\rho$ is a pseudometric on the subset of $\mathcal{P}(\mathcal{Z})$ on which the test integrals are finite.
In particular, the uniform boundedness in (B1) makes $\rho$ finite on all of $\mathcal P(\mathcal Z)$.
Following standard nomenclature \cite{mul:1997,sri-etal:2010}, we retain the term \emph{IPM} (integral probability metric) even though $\rho$ is only a pseudometric in general.
The pseudometric becomes a genuine metric when $\tilde{\mathcal{D}}$ separates path measures in the sense of Definition~\ref{defn:characteristic} below (\S\ref{subsec:wellposedness}), as discussed under the identifiability of the inverse problem.
We refer to $\rho$ as \emph{causal} because the test functionals $f, g$ in $\tilde{\mathcal{D}}$ are progressively measurable, in contrast to classical path-space IPMs such as the sup-norm Wasserstein distances \cite{vil:2008} or the maximum mean discrepancy with full-path kernels \cite{gre-etal:2006}, whose test classes are not required to be adapted.
Hence $\rho$ depends only on the joint distribution of the past trajectory at each evaluation point.
The causal restriction is what aligns $\rho$ with the sequential structure of stochastic control, in the spirit of the adapted Wasserstein distances of \cite{las:2018,bbb:2020}, signature MMDs \cite{che-obe:2022}, and higher-order filtration-sensitive MMDs \cite{sal-lem:2023}.

\begin{rem}\label{rem:rho-marginal-flow}
The pseudometric $\rho$ in \cite{nak:2025} is recovered as the special case where $b, \sigma$ are Markov in the sense that they depend only on the time-$t$ value $\eta_t$ rather than on the full history $\eta_{[0,t]}$, where $f$ depends only on $(t, \eta_t, u)$, and where $g$ depends only on $\eta_T$.
For general path-functional $b, \sigma, f, g$, the pseudometric $\rho$ is genuinely a path-space IPM.
\end{rem}

We close the subsection with three concrete classes of latent costs satisfying the condition (B1), illustrating the range of causal IPMs covered by Theorem~\ref{thm:duality}.
Hereafter, $\mathrm{Lip}_b(\mathbb{R}^d)$ denotes the space of bounded Lipschitz functions $\varphi:\mathbb{R}^d\to\mathbb{R}$, equipped with the bounded-Lipschitz norm $\|\varphi\|_{BL} := \|\varphi\|_\infty + |\varphi|_{\mathrm{Lip}}$, where
\[
|\varphi|_{\mathrm{Lip}} := \sup_{x\neq y}\frac{|\varphi(x) - \varphi(y)|}{|x-y|}
\]
is the Lipschitz seminorm.
The same notation is used on $\mathbb{R}^k$ and on $[0,T]\times\mathbb{R}^d$.
For a finite signed measure $\Delta$ on $\mathbb R^d$, set
\[
 \|\Delta\|_{BL}:=\sup_{\|\varphi\|_{BL}\le1}|\langle\varphi,\Delta\rangle|.
\]
For $t\in[0,T]$, we write $e_t:\mathcal{X}\to\mathbb{R}^d,\ \eta\mapsto\eta_t$, for the time-$t$ evaluation map.

\begin{ex}[Multi-time bounded-Lipschitz functionals]\label{ex:multi-time-BL}
Fix finitely many times $0 \le t_1 < \cdots < t_N \le T$ and take $f_0, g_0$ with $f_0$ bounded below and $g_0\in C_b(\mathcal{X})$.
Let
\[
\tilde{\mathcal{D}} = \Big\{\Big(0,\, \textstyle\sum_{i=1}^N \varphi_i\circ e_{t_i}\Big) : \varphi_i\in\mathrm{Lip}_b(\mathbb{R}^d),\ \textstyle\sum_{i=1}^N \|\varphi_i\|_{BL}\le 1\Big\}.
\]
The class $\tilde{\Phi}$ is convex, symmetric at the origin, and compact in $C([0,T]\times\mathcal{X}\times U, \mathbb{R}^2)$ in the compact-open topology, by the Ascoli--Arzel\`a theorem applied marginal by marginal (each $\varphi_i$ being uniformly bounded and equi-Lipschitz on $\mathbb{R}^d$).
The induced IPM is the multi-marginal bounded-Lipschitz distance
\[
\rho(P,Q)=\sup_{\sum_{i=1}^N\|\varphi_i\|_{BL}\le1}\sum_{i=1}^N\langle\varphi_i,\tilde P_{t_i}-\tilde Q_{t_i}\rangle=\max_{1\le i\le N}\|\tilde P_{t_i}-\tilde Q_{t_i}\|_{BL},
\]
where the last equality is the $\ell^1$--$\ell^\infty$ duality: the upper
bound follows by estimating each summand, and the reverse bound by using a
near-optimal test function in a single maximizing coordinate.
This IPM yields the multi-marginal Tan--Touzi specialization of
Corollary~\ref{cor:tt-recovery} and, for the kinetic cost $\tfrac12|u|^2$,
its Schr\"odinger counterpart; the classical terminal-marginal case is
$N=1$ with $t_1=T$.
\end{ex}

\begin{ex}[Signature-kernel RKHS]\label{ex:signature-MMD}
For a bounded continuous kernel $K:\mathcal{X}\times\mathcal{X}\to\mathbb{R}$ with associated RKHS $\mathcal{H}_K$, take $f_0$ bounded below, $g_0\equiv 0$, and $\tilde{\mathcal{D}} = \{(0,\varphi) : \varphi\in\mathcal{H}_K,\ \|\varphi\|_{\mathcal{H}_K}\le 1\}$.
Signature kernels \cite{che-obe:2022} fit this example whenever the chosen
kernel is continuous for the topology imposed on the state-path space.  For
rough signals, this generally requires replacing $\mathcal X$ by a geometric
$p$-rough-path space equipped with its $p$-variation topology.
Under standard joint-continuity conditions on $K$, (B1) holds and the induced $\rho$ is the signature kernel MMD $\|\mathbb{E}^P[K(\eta,\cdot)] - \mathbb{E}^Q[K(\eta,\cdot)]\|_{\mathcal{H}_K}$.
This ordinary path-law MMD should be distinguished from the higher-order MMDs of \cite{sal-lem:2023}, which incorporate filtration information and are related to adapted Wasserstein topologies.
\end{ex}

\begin{ex}[Neural-network functionals]\label{ex:neural-net}
Let
\[
g_\theta(\eta)=\sum_{j=1}^M\theta_j\,\sigma\big(h_j(t_j,\eta_{t_j},0)+c_j\big)
\]
be a single-hidden-layer network with bounded Lipschitz activation $\sigma$, bounded-Lipschitz features $h_j$, and biases $c_j$.
For parameters in a compact, convex, symmetric set $\Theta\subset\mathbb R^M$, take
$\tilde{\mathcal D}=\{(0,g_\theta):\theta\in\Theta\}$.
Since $\theta\mapsto g_\theta$ is affine, (B1) holds and $\rho$ is a feature-matching distance in the spirit of inverse reinforcement learning \cite{abb-ng:2004,nak:2023}.
\end{ex}

The three examples span a spectrum.
Example~\ref{ex:multi-time-BL} is non-parametric and multi-marginal BL.
Example~\ref{ex:signature-MMD} is infinite-dimensional kernel-Hilbert and, in its present form, compares state-path laws rather than filtered-process equivalence classes.
Example~\ref{ex:neural-net} is finite-dimensional and parametric.

\subsection{The duality theorem}\label{subsec:3.3}

For $\varepsilon\ge 0$, define the family of $\rho$-relaxed admissible systems
\[
\mathcal{V}_{\rho,\varepsilon} = \{\nu\in\mathcal{V} : \rho(P^\nu, \mu)\le\varepsilon\},
\]
and consider the relaxed forward problem
\begin{equation}
\label{eq:3.2}
J^*_\varepsilon := \inf_{\nu\in\mathcal{V}_{\rho,\varepsilon}} J(\nu; f_0, g_0).
\end{equation}

The following theorem applies to each of the preceding test classes under its stated assumptions.

\begin{thm}\label{thm:duality}
Assume \emph{(A1), (A2), and (B1)}. Suppose moreover that
\begin{equation}
\label{eq:3.4}
J^*_0 = \inf_{\nu\in\mathcal{V}_{\rho,0}}\,\mathbb{E}^{\mathbb{P}^\nu}\!\left[\int_0^T f_0\, dt + g_0\right] < \infty.
\end{equation}
Then $V^*$ is finite, the map $\varepsilon\mapsto J^*_\varepsilon$ is non-increasing on $[0,\infty)$, and
\begin{equation}
\label{eq:duality-formula}
V^* = \mathbb{E}^\mu\!\left[\int_0^T f_0\, dt + g_0\right] - \lim_{\varepsilon\searrow 0}\,\inf_{\nu\in\mathcal{V}_{\rho,\varepsilon}}\,\mathbb{E}^{\mathbb{P}^\nu}\!\left[\int_0^T f_0\, dt + g_0\right].
\end{equation}
\end{thm}

The condition \eqref{eq:3.4} asserts non-emptiness of $\mathcal{V}_{\rho, 0}$ and is the path-space analogue of the consistency assumption \cite[(3.1)]{nak:2025}.

Before turning to the proof, we record the structural properties of the suboptimality gap that underlie the Sion-type minimax argument.
For $\nu\in\mathcal{V}$ and $(f,g)\in\tilde{\mathcal{D}}$, define
\begin{equation}
\label{eq:3.3}
\Psi[\nu, (f,g)] = \mathbb{E}^{\mathbb{P}^\nu}\!\left[\int_0^T f\, dt + g\right] - \mathbb{E}^\mu\!\left[\int_0^T f\, dt + g\right].
\end{equation}
The integral defining $\Psi[\nu, (f,g)]$ depends on $\nu$ only through $P^\nu$, so $\Psi$ may be viewed as a function on $\mathcal{Q}\times\tilde{\mathcal{D}}$, where $\mathcal{Q}=\{P^\nu:\nu\in\mathcal{V}\}\subset\mathcal{P}(\mathcal{Z})$.
It is affine in $(f,g)$ and in $P^\nu$.
Hence (B1) gives the concavelike condition required by Sion's minimax theorem \cite[Theorem~4.2]{sio:1958}; the only nontrivial point is the convexlike condition in $\nu$.
In the strong formulation of \cite{nak:2025}, this required existence of an optimal control for each cost, whereas here it follows from convexity of $\mathcal{Q}$.

\begin{lem}\label{lem:Q-convex}
Assume \emph{(A1)} and \eqref{eq:mu0-moment}. Then the set $\mathcal{Q} = \{P^\nu : \nu\in\mathcal{V}\}\subset\mathcal{P}(\mathcal{Z})$ is convex.
\end{lem}

\begin{proof}
Fix \(\nu_i=(\Omega^i,\mathcal F^i,\{\mathcal F^i_t\},\mathbb P^i,B^i,X^i,u^i)\in\mathcal V\), \(i=1,2\), and \(\alpha\in(0,1)\).
On the disjoint union
\[
 \bar\Omega=(\{1\}\times\Omega^1)\sqcup(\{2\}\times\Omega^2)
\]
define
\[
 \bar{\mathcal F}_t
 :=\big\{(\{1\}\times A_1)\sqcup(\{2\}\times A_2):
 A_i\in\mathcal F^i_t,\ i=1,2\big\},
 \qquad 0\le t\le T,
\]
and define \(\bar{\mathcal F}\) analogously with \(A_i\in\mathcal F^i\).
Set
\[
 \bar{\mathbb P}\big((\{1\}\times A_1)\sqcup(\{2\}\times A_2)\big)
 :=\alpha\mathbb P^1(A_1)+(1-\alpha)\mathbb P^2(A_2).
\]
The completeness assumptions on the two original systems imply that \((\bar\Omega,\bar{\mathcal F},\bar{\mathbb P})\) is complete and that \(\bar{\mathcal F}_0\) contains every \(\bar{\mathbb P}\)-null set; right-continuity is inherited branchwise.
In particular, the branch index is \(\bar{\mathcal F}_0\)-measurable.
Define \((\bar B,\bar X,\bar u)=(B^i,X^i,u^i)\) on branch \(i\).
For \(s<t\), conditioning on the branch shows that \(\bar B_t-\bar B_s\) has law \(N(0,(t-s)I_m)\) and is independent of \(\bar{\mathcal F}_s\); hence \(\bar B\) is a Brownian motion.
All remaining admissibility conditions, including the SDE and square-integrability of the control, hold branchwise.
Thus the resulting system \(\bar\nu\) belongs to \(\mathcal V\), and for every Borel \(A\subset\mathcal Z\),
\[
 P^{\bar\nu}(A)=\alpha P^{\nu_1}(A)+(1-\alpha)P^{\nu_2}(A).
\]
Therefore \(\mathcal Q\) is convex.
\end{proof}

Together with (B1), Lemma~\ref{lem:Q-convex} supplies the concavelike--convexlike structure used below, without an optimal-control-existence assumption.

\begin{proof}[Proof of Theorem~\textup{\ref{thm:duality}}]
The proof follows the structure of \cite[Theorem~3.2]{nak:2025}, adapted to the path-space setting.

\smallskip
\noindent
\textup{Step (i).}
By (B1), pick $(f_1, g_1)\in\tilde{\mathcal{D}}$ and $\lambda>0$.
Since $f_0$ is bounded below and $f_1, g_0, g_1$ are bounded, $J(\nu; f_0+\lambda f_1, g_0+\lambda g_1)$ is bounded below uniformly in $\nu\in\mathcal{V}$.
Hence $J^*(f_0+\lambda f_1, g_0+\lambda g_1)>-\infty$.
This yields $V(f_0+\lambda f_1, g_0+\lambda g_1)<\infty$, and so $V^*<\infty$.

By \eqref{eq:3.4}, there exists $\nu_0\in\mathcal{V}$ with $\rho(P^{\nu_0}, \mu)=0$.
By the symmetry of $\tilde{\mathcal{D}}$ at the origin in (B1), for any $(f,g)\in\tilde{\mathcal{D}}$,
\[
\mathbb{E}^{\mathbb{P}^{\nu_0}}\!\left[\int_0^T f\, dt + g\right] = \mathbb{E}^\mu\!\left[\int_0^T f\, dt + g\right].
\]
Hence, for $(f,g)\in\tilde{\mathcal{D}}$ and $\lambda>0$,
\begin{align*}
&\mathbb{E}^\mu\!\left[\int_0^T (f_0+\lambda f)\, dt + (g_0+\lambda g)\right] - J^*(f_0+\lambda f, g_0+\lambda g) \\
&\qquad\ge \mathbb{E}^\mu\!\left[\int_0^T f_0\, dt + g_0\right] - \mathbb{E}^{\mathbb{P}^{\nu_0}}\!\left[\int_0^T f_0\, dt + g_0\right] = -\Psi[\nu_0, (f_0, g_0)].
\end{align*}
Taking the infimum over $(f,g)\in\tilde{\mathcal{D}}$ and $\lambda>0$ yields $V^*\ge -\Psi[\nu_0, (f_0, g_0)]>-\infty$.
Combined with $V^*<\infty$, we obtain finiteness.

\smallskip
\noindent
\textup{Step (ii).}
By (B1) and the affineness of $\Psi$ in $(f,g)$, the map $\Psi[\nu, \cdot]$ is concavelike on $\tilde{\mathcal{D}}$.
For the convexlike condition on $\Psi[\cdot, (f,g)]$, fix $\nu_1, \nu_2\in\mathcal{V}$ and $\alpha\in[0,1]$.
By Lemma~\ref{lem:Q-convex}, choose $\nu_\alpha\in\mathcal{V}$ with $P^{\nu_\alpha} = \alpha P^{\nu_1} + (1-\alpha)P^{\nu_2}$.
Since $\Psi[\cdot, (f,g)]$ is affine in $P^\nu$,
\[
\alpha\Psi[\nu_1, (f,g)] + (1-\alpha)\Psi[\nu_2, (f,g)] = \Psi[\nu_\alpha, (f,g)]
\]
for every $(f,g)\in\tilde{\mathcal{D}}$, which is the convexlike condition required by Sion's minimax theorem.
By (B1), $\tilde{\Phi}$ is compact in $C([0,T]\times\mathcal{X}\times U, \mathbb{R}^2)$ in the compact-open topology, and uniformly bounded by some $M>0$.
The map $(f,g)\mapsto \Psi[\nu, (f,g)]$ is linear in $(f,g)$.

We next verify continuity of $(f,g)\mapsto \Psi[\nu, (f,g)]$ on $\tilde{\mathcal{D}}$.
Let $(f_n, g_n)\to(f,g)$ in $\tilde{\mathcal{D}}$, that is, $\Phi_{f_n, g_n}\to\Phi_{f,g}$ uniformly on every compact subset of $[0,T]\times\mathcal{X}\times U$.
Applying compact-open convergence to the singleton compact $\{(t, X^\nu(\omega), u^\nu_t(\omega))\}\subset [0,T]\times\mathcal{X}\times U$ for each fixed $(t,\omega)$, we obtain pointwise convergence
\[
\Phi_{f_n,g_n}(t,X^\nu(\omega),u^\nu_t(\omega))
\longrightarrow
\Phi_{f,g}(t,X^\nu(\omega),u^\nu_t(\omega))
\]
for every $(t,\omega)\in[0,T]\times\Omega^\nu$.
By Definition~\ref{defn:weak-system}\,(iv) and \eqref{eq:moment-bound}, $\mathbb{E}^{\mathbb{P}^\nu}[\|X^\nu\|_\infty^2 + \int_0^T|u^\nu_t|^2\,dt]<\infty$.
By the uniform boundedness $\|\Phi_{f_n, g_n}\|_\infty \le M$ from (B1) and Lebesgue's dominated convergence theorem with the integrable dominant $2M$ on $[0,T]\times\Omega^\nu$, $\Psi[\nu, (f_n, g_n)]\to \Psi[\nu, (f,g)]$.
The same argument applies to $\Psi$ evaluated at $\mu$ under (A2).
This gives continuity, and in particular upper and lower semicontinuity, of $\Psi[\nu, \cdot]$ on $\tilde{\mathcal{D}}$, as required by Sion's theorem.

For each fixed $\lambda>0$, apply Sion's minimax theorem to
\[
 H_\lambda(\nu,(f,g)):=\Psi[\nu,(f_0,g_0)]+\lambda\Psi[\nu,(f,g)].
\]
The first term is independent of $(f,g)$ and affine in $P^\nu$, so the concavelike and convexlike properties just proved remain valid.  We obtain
\begin{equation}
\label{eq:3.6}
\sup_{(f,g)\in\tilde{\mathcal{D}}}\inf_{\nu\in\mathcal{V}}H_\lambda(\nu,(f,g))
=\inf_{\nu\in\mathcal{V}}\sup_{(f,g)\in\tilde{\mathcal{D}}}H_\lambda(\nu,(f,g)).
\end{equation}

By the representation (B1) of $\mathcal{D}$,
\[
-V^* = \sup_{(f,g)\in\mathcal{D}}\inf_{\nu\in\mathcal{V}}\Psi[\nu,(f,g)]
= \sup_{\lambda>0}\sup_{(f,g)\in\tilde{\mathcal{D}}}\inf_{\nu\in\mathcal{V}}H_\lambda(\nu,(f,g)).
\]
Using \eqref{eq:3.6} and writing
\begin{equation}
\label{eq:3.7}
\hat{J}_\lambda(\nu) = \Psi[\nu, (f_0, g_0)] + \lambda \rho(P^\nu, \mu),
\end{equation}
we obtain
\begin{equation}
\label{eq:3.8}
-V^* = \sup_{\lambda>0}\inf_{\nu\in\mathcal{V}} \hat{J}_\lambda(\nu).
\end{equation}

For any $\varepsilon>0$ and $\lambda>0$, since $\rho(P^\nu, \mu)\le\varepsilon$ for $\nu\in\mathcal{V}_{\rho,\varepsilon}$,
\[
\inf_{\nu\in\mathcal{V}} \hat{J}_\lambda(\nu) \le \inf_{\nu\in\mathcal{V}_{\rho,\varepsilon}} \Psi[\nu, (f_0, g_0)] + \lambda\varepsilon.
\]
Letting $\varepsilon\searrow 0$ and then taking the supremum over $\lambda>0$ yields
\begin{equation}
\label{eq:3.9}
-V^* \le \lim_{\varepsilon\searrow 0}\inf_{\nu\in\mathcal{V}_{\rho,\varepsilon}}\Psi[\nu, (f_0, g_0)] = \lim_{\varepsilon\searrow 0}\left(J^*_\varepsilon - \mathbb{E}^\mu\!\left[\int_0^T f_0\, dt + g_0\right]\right).
\end{equation}

\smallskip
\noindent
\textup{Step (iii).}
The argument here adapts that of the proof of \cite[Theorem~3.1]{nak:2024sb} to the present path-space setting.
Fix $\varepsilon>0$.
Let $\{\lambda_n\}\subset(0,\infty)$ be a positive sequence with $\lambda_n\to\infty$ and
\[
\lim_{n\to\infty}\inf_{\nu\in\mathcal{V}}\hat{J}_{\lambda_n}(\nu) = \sup_{\lambda>0}\inf_{\nu\in\mathcal{V}}\hat{J}_\lambda(\nu),
\]
and let $\{\varepsilon_n\}$ be a positive sequence with $\varepsilon_n\to 0$.
For each $n$, pick $\nu_n\in\mathcal{V}$ with
\[
\hat{J}_{\lambda_n}(\nu_n) \le \inf_{\nu\in\mathcal{V}}\hat{J}_{\lambda_n}(\nu) + \varepsilon_n.
\]
We show
\begin{equation}
\label{eq:3.10}
\lim_{n\to\infty} \lambda_n \rho(P^{\nu_n}, \mu) = 0.
\end{equation}

Suppose, for contradiction, that $\limsup_{n\to\infty} \lambda_n\rho(P^{\nu_n}, \mu) = 5\delta$ for some $\delta>0$.
Choose a subsequence $\{n_k\}$ realizing this $\limsup$.
By assumption \eqref{eq:3.4} we may take the same $\nu_0\in\mathcal{V}$ as in Step (i), with $\rho(P^{\nu_0}, \mu)=0$, so that $\hat{J}_{\lambda_n}(\nu_0) = \Psi[\nu_0, (f_0,g_0)]$ does not depend on $n$.
Therefore $\hat{J}_{\lambda_n}(\nu_n)\le \Psi[\nu_0,(f_0,g_0)]+\varepsilon_n$ is bounded in $n$.
Pass to a further subsequence, still denoted $\{n_k\}$, with $\hat{J}_{\lambda_{n_k}}(\nu_{n_k})\to \kappa<\infty$.

Set $\bar\lambda_m = \lambda_{n_{k_m}}$, $\bar\nu_m = \nu_{n_{k_m}}$, $\bar\gamma_m = \rho(P^{\bar\nu_m}, \mu)$, $\bar\varepsilon_m = \varepsilon_{n_{k_m}}$.
Choose $m_0, m_1$ so that $\kappa < \hat{J}_{\bar\lambda_{m_0}}(\bar\nu_{m_0}) + \delta$, $\hat{J}_{\bar\lambda_{m_1}}(\bar\nu_{m_1}) < \kappa + \delta$, $\bar\lambda_{m_1} > 7\bar\lambda_{m_0}$, and $3\delta + \bar\varepsilon_{m_0} < \bar\lambda_{m_1}\bar\gamma_{m_1} < 7\delta$.
Then
\begin{align*}
\kappa &< \hat{J}_{\bar\lambda_{m_0}}(\bar\nu_{m_0}) + \delta
 \le \inf_\nu \hat{J}_{\bar\lambda_{m_0}}(\nu) + \bar\varepsilon_{m_0} + \delta
 \le \hat{J}_{\bar\lambda_{m_0}}(\bar\nu_{m_1}) + \bar\varepsilon_{m_0} + \delta \\
&= \Psi[\bar\nu_{m_1}, (f_0, g_0)] + \bar\lambda_{m_0}\bar\gamma_{m_1} + \bar\varepsilon_{m_0} + \delta.
\end{align*}
Using $\bar\lambda_{m_0}\bar\gamma_{m_1} < \tfrac{1}{7}\bar\lambda_{m_1}\bar\gamma_{m_1}$,
\[
\bar\lambda_{m_0}\bar\gamma_{m_1} + \bar\varepsilon_{m_0} + \delta < \frac{1}{7}\bar\lambda_{m_1}\bar\gamma_{m_1} + \bar\varepsilon_{m_0} + \delta < 2\delta + \bar\varepsilon_{m_0} < \bar\lambda_{m_1}\bar\gamma_{m_1} - \delta.
\]
Hence $\kappa < \Psi[\bar\nu_{m_1}, (f_0, g_0)] + \bar\lambda_{m_1}\bar\gamma_{m_1} - \delta = \hat{J}_{\bar\lambda_{m_1}}(\bar\nu_{m_1}) - \delta < \kappa$, a contradiction.
This proves \eqref{eq:3.10}.

In particular, for all sufficiently large $n$ we have $\rho(P^{\nu_n}, \mu)\le\varepsilon$, so $\nu_n\in\mathcal{V}_{\rho,\varepsilon}$.
Thus
\begin{align*}
\inf_{\nu\in\mathcal{V}}\hat{J}_{\lambda_n}(\nu)
&\ge \hat{J}_{\lambda_n}(\nu_n) - \varepsilon_n
= \Psi[\nu_n, (f_0, g_0)] + \lambda_n\rho(P^{\nu_n}, \mu) - \varepsilon_n \\
&\ge \inf_{\nu\in\mathcal{V}_{\rho,\varepsilon}}\Psi[\nu, (f_0, g_0)] + \lambda_n\rho(P^{\nu_n}, \mu) - \varepsilon_n.
\end{align*}
Letting $n\to\infty$ and using \eqref{eq:3.10}, we obtain
\[
-V^* = \sup_{\lambda>0}\inf_{\nu\in\mathcal{V}}\hat{J}_\lambda(\nu) \ge \inf_{\nu\in\mathcal{V}_{\rho,\varepsilon}}\Psi[\nu, (f_0, g_0)].
\]
Letting $\varepsilon\searrow 0$, we obtain
\begin{equation}
\label{eq:3.11}
-V^* \ge \lim_{\varepsilon\searrow 0}\inf_{\nu\in\mathcal{V}_{\rho,\varepsilon}}\Psi[\nu, (f_0, g_0)] = \lim_{\varepsilon\searrow 0}\left(J^*_\varepsilon - \mathbb{E}^\mu\!\left[\int_0^T f_0\, dt + g_0\right]\right).
\end{equation}

Combining \eqref{eq:3.9} and \eqref{eq:3.11} yields \eqref{eq:duality-formula}.
The monotonicity of $\varepsilon\mapsto J^*_\varepsilon$ is immediate from $\mathcal{V}_{\rho,\varepsilon_1}\subset\mathcal{V}_{\rho,\varepsilon_2}$ for $\varepsilon_1\le\varepsilon_2$.
\end{proof}

\subsection{A causal duality theorem}\label{subsec:3.4}

Theorem~\ref{thm:duality} admits a Lagrangian-dual reformulation that subsumes and extends the marginal-constrained dualities of Mikami and Thieullen \cite{mik-thi:2006} and Tan and Touzi \cite{tan-tou:2013}.
We first state the abstract corollary and then record its single- and finite-marginal specializations.

\begin{cor}[Causal duality]\label{cor:lagrangian-duality}
Under the assumptions of Theorem~\textup{\ref{thm:duality}},
\begin{equation}
\label{eq:lagrangian-formula}
\lim_{\varepsilon\searrow0}\inf_{\nu\in\mathcal V_{\rho,\varepsilon}}
J(\nu;f_0,g_0)
=\sup_{\substack{\lambda>0\\(f,g)\in\tilde{\mathcal D}}}
\left\{J^*(f_0+\lambda f,g_0+\lambda g)
-\lambda\mathbb E^\mu\!\left[\int_0^T f\,dt+g\right]\right\}.
\end{equation}
\end{cor}

\begin{proof}
By the definition of $V^*$ and the representation (B1) of $\mathcal{D}$,
\begin{align*}
-V^* &= \sup_{(f,g)\in\mathcal{D}}\left\{J^*(f,g) - \mathbb{E}^\mu\!\left[\int_0^T f\, dt + g\right]\right\} \\
     &= \sup_{\lambda>0,\, (f,g)\in\tilde{\mathcal{D}}}
     \left\{J^*(f_0+\lambda f,g_0+\lambda g)
     -\mathbb{E}^\mu\!\left[\int_0^T(f_0+\lambda f)\,dt+g_0+\lambda g\right]\right\}.
\end{align*}
This and \eqref{eq:duality-formula} give $\lim_{\varepsilon\searrow 0} J^*_\varepsilon = \mathbb{E}^\mu[\int_0^T f_0\,dt + g_0] - V^*$,
which directly leads to \eqref{eq:lagrangian-formula}.
\end{proof}

The right-hand side of \eqref{eq:lagrangian-formula} is the Lagrangian dual of the forward problem with a soft causal-IPM constraint.  Here $\lambda > 0$ is a Lagrange multiplier and $(f,g)\in\tilde{\mathcal{D}}$ is a unit-class direction of constraint violation.
The duality is exact by Theorem~\ref{thm:duality}.

To pass from the relaxed limit in Theorem~\ref{thm:duality} to a hard constrained problem, a compactness hypothesis is genuinely needed in path space.  We use the following condition rather than incorrectly deducing compactness of strong $L^2$ controls from an energy bound:
\begin{enumerate}
\item[(C1)] For every $a\in\mathbb R$, the set
\[
 \mathcal K_a:=\{P^\nu:\nu\in\mathcal V,\ J(\nu;f_0,g_0)\le a\}
\]
is relatively compact in the weak topology of $\mathcal P(\mathcal Z)$, its weak closure $\overline{\mathcal K_a}^{\,w}$ is contained in $\mathcal Q$, and the map $P\mapsto J(P;f_0,g_0)$ is lower semicontinuous on $\overline{\mathcal K_a}^{\,w}$.
\end{enumerate}
Here $\mathcal Z$ has the product of the uniform topology on $\mathcal X$
and the strong $L^2$ topology on $\mathbb U$, as fixed in \S\ref{subsec:2.1}.
Conditions of this type are standard in relaxed-control compactification;
see \cite{elkaroui-nguyen-jeanblanc:1987} for compact control spaces and
\cite{haussmann-lepeltier:1990} for noncompact controls under coercivity in a
martingale formulation; see also \cite{kurtz-stockbridge:1998} for controlled
martingale problems.  The Brownian example below uses a weaker topology;
Remark~\ref{rem:weak-energy-stability} states the corresponding extension.

We next establish a continuity property of the unconstrained-forward value $g\mapsto J^*(f_0,g)$.
This allows the Mikami--Thieullen and Tan--Touzi dualities below to be stated directly with $C_b$ test classes, rather than the smaller $\mathrm{Lip}_b$ classes that the Lagrangian-dual reparametrization naturally produces.

\begin{lem}\label{lem:cb-continuity}
Assume \emph{(C1)}.
Let $f_0$ satisfy the growth and lower-bound conditions in \textup{(B1)}, and suppose $J^*(f_0,0)<\infty$.
Let $\{g_n\}\subset C_b(\mathcal{X})$ and $g\in C_b(\mathcal{X})$ satisfy
\begin{enumerate}
\item[\emph{(i)}] $g_n(\eta) \to g(\eta)$ uniformly on every compact subset of $\mathcal{X}$, and
\item[\emph{(ii)}] $\sup_n\|g_n\|_\infty < \infty$.
\end{enumerate}
Then $J^*(f_0,g_n)\to J^*(f_0,g)$ as $n\to\infty$.
\end{lem}

\begin{proof}
Set $M := \sup_n\|g_n\|_\infty + \|g\|_\infty < \infty$ and $\mathcal{V}_a := \{\nu\in\mathcal{V} : J(\nu; f_0,0)\le a\}$ for $a\in\mathbb R$.

By (C1), the state-path marginals of $\{P^\nu:\nu\in\mathcal V_a\}$ are tight in $\mathcal P(\mathcal X)$.
That is, for every $\delta>0$ there is a compact $K_\delta\subset\mathcal{X}$ with $\sup_{\mathcal{V}_a} \mathbb{P}^\nu(X^\nu\notin K_\delta)\le\delta$.

For $\nu\in\mathcal{V}_a$, $|\mathbb{E}^\nu[(g_n - g)(X^\nu)]| \le \sup_{K_\delta}|g_n - g| + 2M\delta$.
For fixed $K_\delta$, the first term tends to $0$ as $n\to\infty$ by hypothesis (i), so $\limsup_n\sup_{\nu\in\mathcal{V}_a}|\mathbb{E}^\nu[(g_n-g)(X^\nu)]| \le 2M\delta$.
Letting $\delta\searrow 0$ then gives
\begin{equation}
\label{eq:gn-conv-uniform}
\lim_{n\to\infty}\sup_{\nu\in\mathcal{V}_a}\big|\mathbb{E}^\nu[(g_n - g)(X^\nu)]\big| = 0.
\end{equation}

Take $a := J^*(f_0,0) + 2M + 1$.
For any $\delta\in(0,1)$, pick $\nu^*\in\mathcal{V}$ with $J(\nu^*; f_0,g)\le J^*(f_0,g) + \delta$.
Then $J(\nu^*; f_0,0)\le J^*(f_0,g) + \delta + \|g\|_\infty\le a$, so $\nu^*\in\mathcal{V}_a$.
By \eqref{eq:gn-conv-uniform},
\[
J^*(f_0,g_n)\le J(\nu^*;f_0,g)+\mathbb{E}^{\nu^*}[(g_n-g)(X^{\nu^*})]\longrightarrow J(\nu^*;f_0,g)\le J^*(f_0,g)+\delta.
\]
Hence $\limsup_n J^*(f_0,g_n)\le J^*(f_0,g) + \delta$.
Letting $\delta\searrow 0$ gives $\limsup_n J^*(f_0,g_n)\le J^*(f_0,g)$.

For each $n$, pick $\nu_n\in\mathcal{V}$ with $J(\nu_n; f_0,g_n)\le J^*(f_0,g_n) + 1/n$.
Since $J^*(f_0,g_n)\le J^*(f_0,0) + \|g_n\|_\infty\le J^*(f_0,0) + M$, one has $J(\nu_n; f_0,0)\le J(\nu_n; f_0,g_n) + \|g_n\|_\infty\le J^*(f_0,0) + 2M + 1/n\le a$, so $\nu_n\in\mathcal{V}_a$.
By \eqref{eq:gn-conv-uniform},
\[
J^*(f_0,g)\le J(\nu_n;f_0,g_n)+\mathbb{E}^{\nu_n}[(g-g_n)(X^{\nu_n})]\le J^*(f_0,g_n)+1/n+o(1),
\]
so $J^*(f_0,g)\le\liminf_n J^*(f_0,g_n)$.

Combining the two bounds gives $J^*(f_0,g_n)\to J^*(f_0,g)$.
\end{proof}

\subsubsection*{Consistency checks: marginal-constrained specializations}

We record the finite-marginal consequence and then its classical single-marginal specializations.
Fix
\(0=t_0<t_1<\cdots<t_N=T\) and target laws
\(\mu^{(0)},\ldots,\mu^{(N)}\), with \(\mu^{(0)}=\mu_0\), and define
\begin{equation}
\label{eq:3.16}
 \mathsf P_{\mathrm{TT}}
 :=\inf\{J(\nu;f_0,g_0):\nu\in\mathcal V,\
 \tilde P^\nu_{t_i}=\mu^{(i)},\ i=0,\ldots,N\}.
\end{equation}
Let
\begin{equation}
\label{eq:3.14}
 \tilde{\mathcal D}
 =\left\{\left(0,\sum_{i=0}^N\varphi_i\circ e_{t_i}\right):
 \varphi_i\in\mathrm{Lip}_b(\mathbb R^d),\
 \sum_{i=0}^N\|\varphi_i\|_{BL}\le1\right\},
\end{equation}
and choose an observation whose \(t_i\)-marginals are \(\mu^{(i)}\).

\begin{cor}[Multi-marginal Tan--Touzi duality]\label{cor:tt-recovery}
Assume \emph{(A1), (A2), (B1), and (C1)} with \(\tilde{\mathcal D}\) as in
\eqref{eq:3.14}, and suppose \(\mathsf P_{\mathrm{TT}}<\infty\). Then
\begin{equation}
\label{eq:tt-recovery-formula}
 \mathsf P_{\mathrm{TT}}
 =\sup_{(\varphi_i)\in C_b(\mathbb R^d)^{N+1}}
\left\{J^*\!\left(f_0,g_0+\sum_{i=0}^N\varphi_i\circ e_{t_i}\right)
-\sum_{i=0}^N\langle\varphi_i,\mu^{(i)}\rangle\right\}.
\end{equation}
\end{cor}

For \(N=1\) with only the terminal marginal constrained, this agrees with the
Tan--Touzi duality \cite[Theorem~3.6]{tan-tou:2013} on the overlap of hypotheses.

\begin{proof}
The \(\ell^1\)--maximum-norm duality gives \(\rho(P,Q)=\max_i\|\tilde P_{t_i}-\tilde Q_{t_i}\|_{BL}\).  Hence (C1) and the bounded-Lipschitz characterization of weak convergence give \(\lim_{\varepsilon\searrow0}J^*_\varepsilon=\mathsf P_{\mathrm{TT}}\).  Apply Corollary~\ref{cor:lagrangian-duality}, set \(\psi_i=\lambda\varphi_i\), and use componentwise bounded mollification with Lemma~\ref{lem:cb-continuity} to pass from \(\mathrm{Lip}_b^{N+1}\) to \(C_b^{N+1}\).
\end{proof}

\begin{rem}[Single-terminal-marginal and Schr\"odinger specializations]
\label{rem:single-marginal-specializations}
Take $N=1$, $t_1=T$, and $g_0=0$ in Corollary~\ref{cor:tt-recovery}.
Since $X_0\sim\mu_0$ is fixed, the initial-potential term cancels from
\eqref{eq:tt-recovery-formula}.  Thus, for a target terminal marginal
$\mu_T\in\mathcal P(\mathbb R^d)$,
\begin{equation}
\label{eq:mt-recovery-formula}
 \mathsf P_{\mathrm{MT}}(f_0;\mu_T)
 :=\inf_{\substack{\nu\in\mathcal V\\ \tilde P^\nu_T=\mu_T}}J(\nu;f_0,0)
 =\sup_{\psi\in C_b(\mathbb R^d)}
 \{J^*(f_0,\psi\circ e_T)-\langle\psi,\mu_T\rangle\}.
\end{equation}
On the overlap of hypotheses, this is the Lagrangian form of the
Mikami--Thieullen HJB duality \cite[Theorem~2.1]{mik-thi:2006}.

For $f_0=\tfrac12|u|^2$, $b=u$, $\sigma=I_d$, and $U=\mathbb R^d$, the
fixed-initial-law Cole--Hopf representation is
\begin{equation}
\label{eq:3.mt-coleHopf}
 J^*(\frac12|u|^2,\psi\circ e_T)
 =-\int_{\mathbb R^d}\log\mathbb E^{\mathbb P_x^W}
   [e^{-\psi(X_T)}],\mu_0(dx).
\end{equation}
The classical Schr\"odinger duality follows directly from
Corollary~\ref{cor:multimarginal-schrodinger} below with $N=1$, without
assuming \textup{(C1)}.  The logarithm remains inside the $\mu_0$-integral
because the initial law is fixed
and becomes a single logarithm for a Dirac initial law
(cf.\ \cite{jam:1975,nut:2022}).
\end{rem}

\begin{cor}[Multi-marginal Schr\"odinger bridge]
\label{cor:multimarginal-schrodinger}
In \eqref{eq:3.16}, take $b=u$, $\sigma=I_d$, $U=\mathbb R^d$,
$f_0=\tfrac12|u|^2$, and $g_0=0$.  Suppose $\mathsf P_{\mathrm{TT}}<\infty$.
Then $\mathsf P_{\mathrm{TT}}$ equals
\begin{equation}
\label{eq:multimarginal-schrodinger}
 \sup_{(\psi_i)\in C_b(\mathbb R^d)^{N+1}}
 \left\{-\int\log\mathbb E^{\mathbb P_x^W}
 \!\left[\exp\!\left(-\sum_{i=0}^N\psi_i(X_{t_i})\right)\right]\mu_0(dx)
 -\sum_{i=0}^N\langle\psi_i,\mu^{(i)}\rangle\right\}.
\end{equation}
\end{cor}

\begin{proof}
Let $\xi\sim\mu_0$ be independent of a Brownian motion $B$, and let $R$
be the law of $\xi+B$ on $\mathcal X$.  Equivalently,
$R=\int\mathbb P_x^W\,\mu_0(dx)$.  For an admissible system $\nu$, let
$Q$ be the law of $X^\nu$ and let $Q_x$ be its conditional law given
$X^\nu_0=x$.  The entropy chain rule and the conditional entropy--energy
inequality give
\[
H(Q\mid R)=\int H(Q_x\mid\mathbb P_x^W)\,\mu_0(dx)
\le\frac12\mathbb E^{\mathbb P^\nu}\!\int_0^T|u_t^\nu|^2dt.
\]
Conversely, if $Q_0=\mu_0$ and $H(Q\mid R)<\infty$, the conditional
F\"ollmer-drift representation \cite{fol:1988} gives a weak admissible
system with state-path law $Q$ and energy $H(Q\mid R)$.
Consequently, writing $Q_t:=Q\circ X_t^{-1}$, we have
\[
\mathsf P_{\mathrm{TT}}
=\inf_{\substack{Q\in\mathcal P(\mathcal X),\ Q_0=\mu_0\\
Q_{t_i}=\mu^{(i)},\ i=1,\ldots,N}}H(Q\mid R).
\]
For a tuple $m=(m_i)_{i=1}^N$ of finite
signed measures, let $I(m)$ denote the same entropy infimum with $m_i$ in
place of $\mu^{(i)}$, and set $I(m)=+\infty$ if no such $Q$ exists.
Entropy sublevels relative to $R$ are weakly compact, and the marginal maps
are weakly continuous.  Thus $I$ is proper, convex, and lower semicontinuous.
Fenchel--Moreau duality yields
\[
I((\mu^{(i)})_{i=1}^N)
=\sup_{(\psi_i)\in C_b(\mathbb R^d)^N}
\left\{\sum_{i=1}^N\langle\psi_i,\mu^{(i)}\rangle
-\sup_{Q:Q_0=\mu_0}\left(\mathbb E^Q\!\left[\sum_{i=1}^N\psi_i(X_{t_i})\right]-H(Q\mid R)\right)\right\}.
\]
Disintegrating $Q$ and $R$ over their common initial law and applying the
Gibbs variational formula at each initial state $x$ identifies the inner
supremum as
\[
\int\log\mathbb E^{\mathbb P_x^W}
\!\left[\exp\!\left(\sum_{i=1}^N\psi_i(X_{t_i})\right)\right]\mu_0(dx).
\]
For each $x$, the maximizing conditional law has density proportional to
$\exp(\sum_{i=1}^N\psi_i(X_{t_i}))$ with respect to $\mathbb P_x^W$.
Replace $\psi_i$ by $-\psi_i$.  Adding the $i=0$ term does not change the
result, since $X_{t_0}=X_0=x$ and $\mu^{(0)}=\mu_0$.
\end{proof}

\begin{rem}
Corollary~\ref{cor:tt-recovery} remains valid for path-dependent coefficients
and costs under its stated assumptions, without assuming a classical solution
of an associated (possibly path-dependent) Hamilton--Jacobi--Bellman equation.
The Brownian multi-marginal bridge in
Corollary~\ref{cor:multimarginal-schrodinger} instead follows directly from
entropy duality and does not require \textup{(C1)}.
Continuum marginal-flow constraints can be treated with time-dependent test
potentials, but are omitted here to keep the focus on genuinely path-dependent
constraints.
\end{rem}

\subsection{Conditional Schr\"odinger bridges with path-functional constraints}\label{subsec:conditional-schrodinger}

The duality framework of \S\ref{subsec:3.4} applies to Schr\"odinger bridges
that constrain the law of a path-functional $F(X)$ rather than a marginal
$X_{t_i}$.  It includes the classical bridge ($F=e_T$), joint multi-time laws
($F=(e_{t_i})_i$), and constraints on path-integrals, extrema, and, on a
rough-path state space, signatures \cite{che-obe:2022,sal-lem:2023}.
Such constraints retain genuinely path-dependent information, such as
cumulative exposure or peak deviation, beyond the marginal-flow framework of
\cite{nak:2025} and the separate finite-marginal constraints of
\cite{tan-tou:2013}.
Conversely, suppose that every $(f,g)\in\tilde{\mathcal D}$ depends only on
$(t,\eta_t,u)$, with $g$ depending on $\eta_T$, that $b$ and $\sigma$ are
Markovian, and that $\mu$ is determined by its marginal flow.  Then $\rho$ in
\eqref{eq:rho-IPM} reduces to the marginal-flow pseudometric of
\cite[\S 3]{nak:2025}, and Theorem~\ref{thm:duality} recovers
\cite[Theorem~3.2]{nak:2025}.

\paragraph{The path-functional Schr\"odinger bridge problem.}
Fix $b(t,\eta,u)=u$, $\sigma\equiv I_d$, $U=\mathbb R^d$, and $f_0(t,\eta,u)=\tfrac12|u|^2$, with $g_0\equiv0$.
Let $X_0\sim\mu_0$ and $\int|x|^2\mu_0(dx)<\infty$.
Let $F:\mathcal{X}\to\mathbb{R}^k$ be a Lipschitz path-functional with respect to the uniform metric on $\mathcal{X}$, and let $\pi\in\mathcal{P}(\mathbb{R}^k)$ be a target law for $F(X)$.
We use the notation $\pi$ for this target to avoid confusion with the weak admissible system $\nu$.
Define the \emph{path-functional Schr\"odinger bridge value}
\begin{equation}
\label{eq:Pf-bridge}
\mathsf{P}_F(\mu_0, \pi) := \inf\Big\{\frac12\,\mathbb{E}^{\mathbb{P}^\nu}\!\!\int_0^T |u^\nu_t|^2\, dt : \nu\in\mathcal{V},\ \mathrm{Law}_{P^\nu}(F(X)) = \pi\Big\},
\end{equation}
with the convention that the infimum equals $+\infty$ if the constraint set is empty.

\paragraph{Specialization in the present framework.}
Take the latent test class
\begin{equation}
\label{eq:Pf-D}
\tilde{\mathcal{D}} = \big\{(0,\, \psi\circ F) : \psi\in\mathrm{Lip}_b(\mathbb{R}^k),\ \|\psi\|_{BL}\le 1\big\}.
\end{equation}
By the Lipschitz property of $F$, the composition $\psi\circ F$ belongs to $\mathrm{Lip}_b(\mathcal{X})$ for every $\psi\in\mathrm{Lip}_b(\mathbb{R}^k)$, with $\|\psi\circ F\|_{BL,\mathcal{X}}\le (1+|F|_{\mathrm{Lip}})\|\psi\|_{BL}$.
Hence $\tilde{\mathcal{D}}$ is convex, symmetric, and compact in $C_b(\mathcal{X})$ in the topology of uniform convergence on compact subsets, so (B1) is satisfied.
The induced causal IPM acts on path measures through the pushforward by $F$.
We have
\begin{equation}
\label{eq:Pf-rho}
\rho(P, Q) = \sup_{\|\psi\|_{BL}\le 1}\big\{\langle \psi, F_*\tilde P - F_*\tilde Q\rangle\big\} = \big\|F_*\tilde P - F_*\tilde Q\big\|_{BL},
\end{equation}
where $F_*\tilde P\in\mathcal{P}(\mathbb{R}^k)$ denotes the pushforward of the path-marginal $\tilde P$ under $F$.
The hard constraint $\rho(P^\nu, \mu) = 0$ is therefore equivalent to $F_*\tilde{P^\nu} = \pi$, where $\mu\in\mathcal{P}(\mathcal{Z})$ is any observation with $F_*\tilde\mu = \pi$.

\begin{cor}[Path-functional Schr\"odinger duality]\label{cor:path-schrodinger}
Assume the setting above and suppose $\mathsf{P}_F(\mu_0, \pi) < \infty$.
Then
\begin{equation}
\label{eq:Pf-dual}
\mathsf{P}_F(\mu_0, \pi) = \sup_{\psi\in C_b(\mathbb{R}^k)}\Big\{
-\int_{\mathbb R^d}\log\mathbb E^{\mathbb P_x^W}\!\big[e^{-\psi(F(X))}\big]\mu_0(dx)
- \langle\psi, \pi\rangle\Big\},
\end{equation}
where $\mathbb{P}^W$ is the Wiener measure on $\mathcal{X}$ with $\hat X = X_0 + B$ for $X_0\sim\mu_0$ independent of the Brownian motion $B$.
\end{cor}

\begin{proof}
Apply the entropy--energy equality and Fenchel--Moreau argument from the
proof of Corollary~\ref{cor:multimarginal-schrodinger}, now with the continuous
constraint map $F$ in place of the evaluations $(e_{t_i})_{i=1}^N$.
The resulting dual formula is
\[
\mathsf{P}_F(\mu_0,\pi) = \sup_{\tilde\psi\in C_b(\mathbb{R}^k)}\!\Big\{J^*\!\big(\frac12|u|^2, \tilde\psi\circ F\big) - \langle\tilde\psi, \pi\rangle\Big\}.
\]
The fixed-initial-law path-space Cole--Hopf representation
\[
J^*(\frac12|u|^2,g)
=-\int\log\mathbb E^{\mathbb P_x^W}[e^{-g(X)}]\,\mu_0(dx),
\qquad g\in C_b(\mathcal X),
\]
from \cite{jam:1975,nut:2022,fol:1988}, applied with $g=\tilde\psi\circ F$, yields \eqref{eq:Pf-dual}.
If the supremum is attained at $\psi^*$, differentiation along bounded
continuous perturbations shows that the corresponding conditional Gibbs
tilt has $F$-law $\pi$ and attains the primal value.
\end{proof}

We next give an explicit causal-feedback representation of the optimal control achieving the bridge value, which constitutes the genuine path-dependent content of the conditional Schr\"odinger bridge problem.

\begin{prop}[Causal-feedback representation of the optimal bridge]\label{prop:path-feedback}
Under the hypotheses of Corollary~\textup{\ref{cor:path-schrodinger}}, suppose the supremum in \eqref{eq:Pf-dual} is attained at some $\psi^*\in C_b(\mathbb{R}^k)$.
Define
\begin{equation}
\label{eq:doob-h}
h^*(t, \eta_{[0,t]}) := \mathbb{E}^{\mathbb{P}^W}\!\big[\exp\!\big(-\psi^*(F(\eta_{[0,t]}\oplus B_{[t,T]}))\big)\big],
\end{equation}
where $\eta_{[0,t]}\oplus B_{[t,T]}\in\mathcal{X}$ denotes the path obtained by concatenating the deterministic history $\eta_{[0,t]}$ with the Brownian increments on $[t,T]$.
Assume that $h^*$ admits a non-anticipative extension to the stopped-path
space of c\`adl\`ag $\mathbb R^d$-valued paths, continuous at continuous paths
and at $t=T$, which belongs on $[0,T)$ to the Dupire class $C_b^{1,2}$ of
\cite[Definition~3.6]{con-fou:2013}.  Finally, assume
\begin{equation}
\label{eq:feedback-energy}
\mathbb E^{\mathbb P^W}\!\left[
 \frac{e^{-\psi^*(F(\hat X))}}{h^*(0,X_0)}
 \int_0^T\!\big|\nabla_x\log h^*(t,\hat X_{[0,t]})\big|^2dt
\right]<\infty.
\end{equation}
Then $\mathsf{P}_F(\mu_0,\pi)$ is attained by the controlled diffusion with the \emph{causal} feedback
\begin{equation}
\label{eq:opt-drift-causal}
u^*_t = \nabla_{x}\log h^*(t, X^{u^*}_{[0,t]}),
\qquad dt\otimes d\mathbb P^{u^*}\text{-a.e.}
\end{equation}
Here the gradient is taken with respect to the time-$t$ value $x = \eta_t$ of the path argument.
\end{prop}

\begin{proof}
\textup{Step (i).}
By the Donsker--Varadhan/Csisz\'ar duality applied in the proof of Corollary~\ref{cor:path-schrodinger} (cf.\ \cite{jam:1975,nut:2022,fol:1988}), the optimizer of \eqref{eq:Pf-bridge} corresponds to the path measure
\begin{equation}
\label{eq:Qstar-RN}
\frac{dQ^*}{d\mathbb{P}^W}(\eta)
=\frac{\exp(-\psi^*(F(\eta)))}{h^*(0,\eta_0)}.
\end{equation}
This is the path-space Schr\"odinger bridge between $\mu_0$ and $\pi$ relative to the Wiener reference.
The conditional denominator has expectation one for every fixed initial state, so $Q^*$ has the same initial law $\mu_0$ as $\mathbb{P}^W$; dual optimality gives $F_*Q^*=\pi$.
By the Girsanov--Maruyama theorem, $X$ under $Q^*$ admits the semimartingale decomposition $X_t = X_0 + \int_0^t v^*_s\,ds + \tilde B_t$, where $\tilde B$ is a $Q^*$-Brownian motion and $v^*$ is an $\{\mathcal{F}_t\}$-adapted drift satisfying $\mathbb{E}^{Q^*}\int_0^T |v^*_t|^2\, dt < \infty$.

\textup{Step (ii).}
For $0\le t\le T$, the Radon--Nikodym derivative restricted to $\mathcal{F}_t$ equals the conditional expectation
\[
\frac{dQ^*|_{\mathcal{F}_t}}{d\mathbb{P}^W|_{\mathcal{F}_t}}(\omega)
=\frac{\mathbb{E}^{\mathbb{P}^W}[\exp(-\psi^*(F(\hat X)))\mid\mathcal F_t](\omega)}{h^*(0,X_0(\omega))}
=\frac{h^*(t,X_{[0,t]}(\omega))}{h^*(0,X_0(\omega))}.
\]
The second equality is the Markov property of $\mathbb{P}^W$ on the residual interval $[t,T]$.
Conditioning on $\mathcal{F}_t$ replaces the prefix path by its realized history and integrates over Brownian increments on $[t,T]$, giving \eqref{eq:doob-h}.
Hence $h^*(t,X_{[0,t]})/h^*(0,X_0)$ is the $\mathbb{P}^W$-density process of $Q^*$.
Moreover, $h^*(t,X_{[0,t]})=\mathbb E^{\mathbb P^W}[e^{-\psi^*(F(\hat X))}\mid\mathcal F_t]$
is a bounded $\mathbb P^W$-martingale.  The assumed $C_b^{1,2}$ regularity
and functional It\^o's formula \cite[Theorem~4.1]{con-fou:2013} decompose
it into a finite-variation term and the stochastic integral with integrand
$\nabla_xh^*(t,X_{[0,t]})$.  Uniqueness of the semimartingale decomposition
makes the finite-variation term zero.  Thus
\[
dh^*(t,X_{[0,t]})=\nabla_xh^*(t,X_{[0,t]})\,dB_t.
\]
Thus the stochastic logarithm of the density process is
$\nabla_x\log h^*(t,X_{[0,t]})$.  The integrability condition
\eqref{eq:feedback-energy} is precisely its square integrability under $Q^*$.
Consequently, the Girsanov--Maruyama theorem (the underlying Doob $h$-transform principle
goes back to \cite{jam:1974,jam:1975}) gives
\[
v^*_t = \nabla_x \log h^*(t, X_{[0,t]}),
\]
$Q^*$-a.s.\ for Lebesgue-a.e.\ $t$.
Here the gradient is in the time-$t$ value of the path argument.

\textup{Step (iii).}
The measure $Q^*$ has source marginal $\mu_0$, $F$-pushforward $\pi$, and is absolutely continuous with respect to $\mathbb{P}^W$.
Hence the controlled diffusion $dX^{u^*}_t = u^*_t\,dt + d\tilde B_t$ with $u^* = v^*$ is a weak admissible system in $\mathcal{V}$ with $\mathrm{Law}(F(X^{u^*})) = \pi$, and is feasible for \eqref{eq:Pf-bridge}.
Its quadratic energy satisfies
\[
\frac12\mathbb{E}^{Q^*}\int_0^T|u^*_t|^2dt
=H(Q^*\mid\mathbb P^W)
=-\int\log h^*(0,x)\,\mu_0(dx)-\langle\psi^*,\pi\rangle,
\]
which equals $\mathsf{P}_F(\mu_0,\pi)$ by \eqref{eq:Pf-dual}.
This proves that $u^*$ attains \eqref{eq:Pf-bridge}.

Causality of the feedback \eqref{eq:opt-drift-causal} is immediate from the path-functional form of $h^*$, which depends on the history $X_{[0,t]}$ only.
The feedback is in general non-Markov in $X_t$.
Indeed, for a general path-functional $F$, the function $h^*(t, \eta_{[0,t]})$ depends on $\eta_{[0,t]}$ through more than just $\eta_t$.
\end{proof}

\begin{rem}[Markov reduction via state augmentation]\label{rem:markov-reduction}
Suppose $F$ admits a finite-dimensional augmenting process $Y_t = G(X_{[0,t]})\in\mathbb{R}^m$ such that $(X, Y)$ is jointly Markov under $\mathbb{P}^W$ and $F(X) = \hat F(X_T, Y_T)$.
Then the causal feedback \eqref{eq:opt-drift-causal} reduces to a Markov feedback on the augmented state,
\begin{equation}
\label{eq:opt-drift-markov}
\begin{aligned}
u^*_t&=\nabla_x\log\hat h^*(t,X_t,Y_t),\\
\hat h^*(t,x,y)&:=\mathbb E^{\mathbb P^W}
\left[\exp\{-\psi^*(\hat F(X_T,Y_T))\}\mid X_t=x,Y_t=y\right].
\end{aligned}
\end{equation}
We list two concrete cases.
\emph{(i)} For $F(\eta) = T^{-1}\int_0^T \eta_s\,ds$ (path-average), $Y_t = \int_0^t X_s\,ds$, and the feedback is Markov on $(t, X_t, Y_t)\in[0,T]\times\mathbb{R}^d\times\mathbb{R}^d$.
\emph{(ii)} For $d=1$ and $F(\eta) = (\sup_t\eta_t, \inf_t\eta_t)$ (extremal statistics), $Y_t = (\sup_{s\le t} X_s, \inf_{s\le t} X_s)$, and the feedback is Markov on $(t, X_t, Y_t)$.
The process $Y_t$ is non-decreasing and its dynamics involve degenerate diffusion on the boundary $\{X_t = \sup_{s\le t} X_s\}\cup\{X_t = \inf_{s\le t} X_s\}$.
For path-functionals $F$ without a finite-dimensional sufficient extension, the optimal feedback is genuinely infinite-dimensional in $X_{[0,t]}$.
Proposition~\ref{prop:path-feedback} then provides a variational characterization that is structurally not reducible to a Markov stochastic control problem.
This is the regime in which the conditional Schr\"odinger bridge \eqref{eq:Pf-bridge} produces genuinely new mathematical content beyond the marginal-flow and finite-marginal-evaluation frameworks of \cite{nak:2025,mik-thi:2006,tan-tou:2013}.
\end{rem}

For the Brownian model, fix an orthonormal basis $(e_j)_{j\ge1}$ of $L^2$
and define
\[
 d_w(u,v):=\sum_{j\ge1}2^{-j}\big(|\langle u-v,e_j\rangle|\wedge1\big).
\]
This metric agrees with the weak $L^2$ topology on every norm-bounded set
\cite[Theorem~3.29]{brezis:2011} and has the same Borel $\sigma$-field as the
norm topology.  The next lemma establishes compactness and lower
semicontinuity in this weaker topology.

\begin{lem}[Weak-energy closure of controlled Brownian laws]
\label{lem:weak-energy-closure}
In the Brownian control model $dX_t=u_tdt+dB_t$ with $X_0=0$, let
$K_t(u):=\int_0^tu_sds$ and equip
$\mathcal Z_w=\mathcal X\times L^2_w([0,T];\mathbb R^d)$ with the product
metric
\[
 d_{\mathcal Z_w}((x,u),(x',u'))
 :=(\|x-x'\|_\infty\wedge1)+d_w(u,u').
\]
For every $a\in\mathbb R$,
\[
 \mathcal Q_a:=\left\{P^\nu:\nu\in\mathcal V,\ 
 \frac12\mathbb E^\nu\|u\|_{L^2}^2\le a\right\}
\]
is relatively compact in $\mathcal P(\mathcal Z_w)$, every limit point is an
admissible controlled Brownian law, and
$P\mapsto\frac12\mathbb E^P\|u\|_{L^2}^2$ is lower semicontinuous.
\end{lem}

\begin{proof}
The assertion is immediate for $a<0$, so assume $a\ge0$.
Write $B_R=\{u:\|u\|_{L^2}\le R\}$.  Markov's inequality gives
$\sup_{P\in\mathcal Q_a}P(B_R^c)\le2a/R^2$, and $B_R$ is $d_w$-compact because
the norm-closed ball $B_R$, equipped with the weak topology of the separable
Hilbert space $L^2$, is compact and metrizable.  The map $K:B_R\to\mathcal X$ is continuous: weak
convergence gives pointwise convergence of the primitives, while
$|K_t(u)-K_s(u)|\le R|t-s|^{1/2}$ upgrades it to uniform convergence.
If $A\subset\mathcal X$ is compact with Wiener measure at least $1-\delta$,
then
\[
 C_{R,\delta}:=\big(A+K(B_R)\big)\times B_R
\]
is compact in $\mathcal Z_w$ and has probability at least
$1-\delta-2a/R^2$ under every $P\in\mathcal Q_a$.  Thus the family has compact
containment.  Let $\overline{\mathcal Z}_w$ be the metric completion of
$\mathcal Z_w$.  It is Polish, so Prokhorov's theorem gives a subsequential
limit $\bar P\in\mathcal P(\overline{\mathcal Z}_w)$.  Since
$C_{R,\delta}$ remains compact, hence closed, in the completion, the
Portmanteau theorem gives
\[
 \bar P(C_{R,\delta})\ge\limsup_nP^n(C_{R,\delta})
 \ge1-\delta-2a/R^2.
\]
Letting $R\to\infty$ and $\delta\to0$ shows that
$\bar P(\mathcal Z_w)=1$.  Moreover, for any bounded continuous function on
$\mathcal Z_w$, its restriction to $C_{R,\delta}$ extends continuously to
$\overline{\mathcal Z}_w$ by the Tietze theorem.  The preceding probability
bound then transfers the convergence to $\mathcal Z_w$.  This proves relative
compactness in $\mathcal P(\mathcal Z_w)$.

Let $P^n\Rightarrow P$ along $\mathcal Q_a$ and put
$W_t=X_t-K_t(u)$.  Fix $s<t$, $\theta\in\mathbb R^d$, and a bounded
continuous cylinder function $G$ of finitely many
$(X_r,K_r(u))$, with rational $r\le s$.  Brownian adaptedness under $P^n$
gives
\begin{equation}
\label{eq:Brownian-characteristic-closure}
 \mathbb E^{P^n}\!\left[G e^{i\theta\cdot(W_t-W_s)}\right]
 =e^{-|\theta|^2(t-s)/2}\mathbb E^{P^n}[G].
\end{equation}
The two integrands in \eqref{eq:Brownian-characteristic-closure} are not
globally continuous for $d_w$.  On each compact set above, however, its
control coordinate lies in $B_R$, so $K$, $W$, and both integrands are
continuous.  Apply the Tietze theorem separately to their real and imaginary
parts.  Weak convergence passes the resulting identity to $P$, while the
localization error is bounded by a constant times
$\delta+2a/R^2$ under both $P^n$ and $P$.  Let first $n\to\infty$, then
$R\to\infty$ and $\delta\to0$.  Hence
\eqref{eq:Brownian-characteristic-closure} holds under $P$.
A monotone-class argument extends it from the rational-time cylinder algebra
to
\[
 \mathcal G_s=\sigma(X_r,K_r(u):r\le s),
\]
where continuity of $X$ and $K(u)$ identifies the sigma-field generated by
rational times with the displayed sigma-field.  The conditional
characteristic-function identity therefore shows that $W$ is a
$\mathcal G_t$-Brownian motion; this remains true after the usual augmentation.

Each finite partial sum in
\[
 \|u\|_{L^2}^2=\sup_N\sum_{j=1}^N|\langle u,e_j\rangle|^2
\]
is $d_w$-continuous.  Thus the energy is nonnegative and lower
semicontinuous, and the Portmanteau theorem yields the full inequality
\[
 \frac12\mathbb E^P\|u\|_{L^2}^2
 \le\liminf_n\frac12\mathbb E^{P^n}\|u\|_{L^2}^2\le a.
\]
It remains to realize the limiting control progressively.  The adapted
continuous processes
\[
 u_t^{(m)}:=m\big(K_t(u)-K_{(t-1/m)^+}(u)\big)
\]
are progressive.  They are the backward Steklov averages of the zero
extension of $u$, so $u^{(m)}\to u$ in $L^2(dt)$ for each $u\in L^2$ and
$\|u^{(m)}\|_{L^2}\le\|u\|_{L^2}$.  Dominated convergence and the finite-energy
bound above therefore give convergence in $L^2(dt\otimes P)$.  An almost
everywhere convergent subsequence supplies a progressive version of $u$.
Finally, $X_0=0$ is preserved under weak convergence and $X=K(u)+W$ by the
definition of $W$.  On the canonical space with the usual augmentation of
$(\mathcal G_t)$, these processes form a weak admissible system with law $P$.
The displayed energy inequality proves the asserted lower semicontinuity.
\end{proof}

Next we verify weak-energy compactness, dual attainment, and feedback
regularity simultaneously.

Set $\mu_0=\delta_0$, $f_0(u)=|u|^2/2$, and $g_0=0$.  For
$\eta\in\mathcal X$, define $F(\eta):=T^{-1}\int_0^T\eta_sds$.
Its Wiener pushforward is $q:=F_*\mathbb P^W=N(0,(T/3)I_d)$.
Choose a nonconstant
$\phi\in C_b^\infty(\mathbb R^d)$ and define
$Z_\phi:=\int e^{-\phi}dq$, $\pi_\phi(da):=Z_\phi^{-1}e^{-\phi(a)}q(da)$,
and $dQ_\phi/d\mathbb P^W:=Z_\phi^{-1}e^{-\phi\circ F}$.
For example, $\phi(a)=\kappa\cos(\xi\cdot a)$ with $\kappa\ne0$ and
$\xi\ne0$ gives a non-Gaussian target.  Use the weak-energy topology
$\mathcal Z_w$ of Lemma~\ref{lem:weak-energy-closure}.

\begin{prop}[Simultaneous verification for a non-Gaussian path-average bridge]
\label{prop:path-average-verification}
For the preceding path-average model:
\begin{enumerate}
\item[\emph{(i)}] the analogues of the compactness, closedness, and
lower-semicontinuity clauses of \emph{(C1)} hold on $\mathcal Z_w$, and the
test-integral maps in \eqref{eq:Pf-D} are continuous under weak convergence
in $\mathcal P(\mathcal Z_w)$;
\item[\emph{(ii)}] the supremum in \eqref{eq:Pf-dual}, with
$\pi=\pi_\phi$, is attained by $\psi^*=\phi$ modulo constants, $Q_\phi$ is
the optimizer, and the bounded-Lipschitz penalty has the finite exact
multiplier $\|\phi\|_{BL}$;
\item[\emph{(iii)}] let $\gamma_d=N(0,I_d)$, $Y_t:=\int_0^tX_sds$,
$r_t:=(T-t)^3/(3T^2)$,
$a_t(x,y,z):=(y+(T-t)x)/T+\sqrt{r_t}z$, and
$h_\phi(t,x,y):=\int e^{-\phi(a_t(x,y,z))}\gamma_d(dz)$.  Writing
$a_t(z):=a_t(X_t,Y_t,z)$, the optimal feedback is
\begin{equation}
\label{eq:path-average-feedback}
 u_t^*=\nabla_x\log h_\phi(t,X_t,Y_t)
 =-\frac{T-t}{T h_\phi(t,X_t,Y_t)}\int e^{-\phi(a_t(z))}\nabla\phi(a_t(z))\gamma_d(dz).
\end{equation}
Thus $h_\phi$ is positive and smooth with bounded
logarithmic spatial derivative, and the hypotheses of
Proposition~\textup{\ref{prop:path-feedback}} hold.
\end{enumerate}
\end{prop}

\begin{proof}
The compactness and lower-semicontinuity claims in (i) follow from
Lemma~\ref{lem:weak-energy-closure}.  For the test-integral claim, each test
has the form $(0,\psi\circ F)$ with $\psi\circ F\in C_b(\mathcal X)$, and the
projection $\mathcal Z_w\to\mathcal X$ is continuous.  Strong $L^2$
compactness fails: an orthonormal deterministic sequence has no strongly
convergent subsequence.

For (ii), the concave dual objective has derivative at $\phi$ in direction
$\chi$ equal to $Z_\phi^{-1}\int\chi e^{-\phi}dq-\langle\chi,\pi_\phi\rangle=0$;
thus $\phi$ is optimal and exponential tilting gives $Q_\phi$ and its required
pushforward.  The entropy variational inequality and the definition of the
bounded-Lipschitz metric give, for every state law $Q$,
\[
 H(Q\mid\mathbb P^W)+\|\phi\|_{BL}
 \|F_*Q-\pi_\phi\|_{BL}
 \ge -\log Z_\phi-\langle\phi,\pi_\phi\rangle,
\]
with equality at $Q_\phi$.  Kinetic energy dominates this entropy, with
equality for the F\"ollmer drift of $Q_\phi$, proving the multiplier claim.

For (iii), conditional on $(X_t,Y_t)=(x,y)$ under Wiener measure,
\[
 F(X)=\frac{y+(T-t)x}{T}+\sqrt{r_t}\,Z,
 \qquad Z\sim N(0,I_d),
\]
and differentiation under the integral gives \eqref{eq:path-average-feedback}.
For a c\`adl\`ag stopped path $\eta_{[0,t]}$, put
$A_t(\eta)=\int_0^t\eta_sds$ and
$H(t,\eta_{[0,t]})=h_\phi(t,\eta_t,A_t(\eta))$.
The Gaussian formula shows that $H$ agrees with \eqref{eq:doob-h} on
continuous paths and gives a non-anticipative extension.  Its vertical
Hessian is
\[
\nabla_{xx}^2H=\left(\frac{T-t}{T}\right)^2
\int D^2(e^{-\phi})(a_t(\eta_t,A_t(\eta),z))\,\gamma_d(dz).
\]
Under flat extension of the stopped path, $A_t(\eta)+(T-t)\eta_t$ is
unchanged, while $r_t'=-(T-t)^2/T^2$.  Gaussian differentiation thus gives
$\partial_t^{\mathrm H}H=-\frac12\operatorname{tr}\nabla_{xx}^2H$,
where $\partial_t^{\mathrm H}$ is Dupire's horizontal derivative.
The bounded derivatives of $\phi$ give the required $C_b^{1,2}$
regularity, and $H$ is continuous at continuous paths and at $t=T$,
where $H(T,\eta)=e^{-\phi(F(\eta))}$ for continuous $\eta$.
Since
$e^{-\|\phi\|_\infty}\le h_\phi\le e^{\|\phi\|_\infty}$ and
$|\nabla_x\log h_\phi|\le\|\nabla\phi\|_\infty$, the feedback is bounded and
square integrable.  Thus \eqref{eq:feedback-energy} and all hypotheses of
Proposition~\ref{prop:path-feedback} hold.
\end{proof}

\begin{ex}[Path-functional constraints]\label{ex:path-functional-constraints}
The choices $F=e_T$ and $F=(e_{t_i})_{i=1}^N$ give, respectively, the
classical terminal constraint and the joint multi-time law; prescribing only
the coordinate marginals yields Corollary~\ref{cor:tt-recovery}.
Corollary~\ref{cor:path-schrodinger} also covers uniform-Lipschitz functionals
such as the path-average $T^{-1}\int_0^T\eta_s\,ds$ and, for $d=1$, the extrema
$(\sup_t\eta_t,\inf_t\eta_t)$.
Higher-order signature constraints instead require a geometric rough-path
state space and continuity in its metric, since they are not continuous on
$\mathcal X$ under the uniform topology.
\end{ex}

\begin{rem}[Generative modeling]\label{rem:conditional-generation}
The path-functional Schr\"odinger bridge \eqref{eq:Pf-bridge} is a continuous-time variational formulation of conditional sampling on path space.
Among controlled diffusions initialized at $\mu_0$ with prescribed path-statistic law $\mathrm{Law}(F(X))=\pi$, it selects the one with minimum quadratic energy, equivalently the one with minimum relative entropy with respect to Wiener \cite{jam:1975,nut:2022}.
Under the differentiability assumptions of Proposition~\ref{prop:path-feedback}, the dual representation furnishes the conditional drift through the vertical logarithmic derivative of $h^*(t,X_{[0,t]})$; the density is normalized conditionally on $X_0$ so that the prescribed initial law is preserved.
\end{rem}

\subsection{Existence, measure separation, and stability}\label{subsec:wellposedness}

We finally separate three logically distinct issues.  Proposition~\ref{prop:existence-inverse} gives existence of an inverse-cost minimizer for a compact model class.  Characteristic test classes determine which features of a path measure are fixed by the zero-IPM constraint.  Under the additional compactness condition (C1), $\Gamma$-convergence and a finite optimal multiplier give stability and a linear error bound.  Measure separation must not be confused with uniqueness of the latent cost: the latter requires a model-specific injectivity argument, such as the LQ argument in Example~\ref{ex:path-LQ} or the conditions of \cite{nak:2023}.

\paragraph{Measure identification via characteristic test classes.}
The causal IPM $\rho$ defined in \eqref{eq:rho-IPM} is in general a \emph{pseudometric}.
That is, two distinct path measures may have $\rho(P, Q) = 0$ if they agree on all test integrals of $\tilde{\mathcal{D}}$.
The strength of the path-measure identification hinges on whether $\rho$ is in fact a metric.
This is exactly the question of whether the latent test class $\tilde{\mathcal{D}}$ is rich enough to separate path measures.
We formalize this through the notion of a \emph{characteristic} test class, by analogy with characteristic kernels in the maximum mean discrepancy literature \cite{che-obe:2022,sri-etal:2010}.

\begin{defn}[Characteristic test class]\label{defn:characteristic}
Let $\mathcal{S}\subset\mathcal{P}(\mathcal{Z})$ be a subset of path measures.
The class $\tilde{\mathcal{D}}$ is said to be \emph{$\mathcal{S}$-characteristic} if, for every $P, Q\in\mathcal{S}$,
\[
\rho(P, Q) = 0 \implies P = Q.
\]
\end{defn}

The natural choice of $\mathcal{S}$ in the present setting is the second-moment-bounded subset $\mathcal{P}_M(\mathcal{Z}) := \{P \in \mathcal{P}(\mathcal{Z}) : \mathbb{E}^P[\|X\|_\infty^2 + \int_0^T |u_t|^2\,dt] \le M\}$, intersected with $\mathcal{Q}\cup\{\mu\}$.
When $\tilde{\mathcal{D}}$ is $\mathcal{S}$-characteristic, $\rho|_{\mathcal{S}\times\mathcal{S}}$ is a metric.  Additional convergence-determining assumptions are needed before comparing its topology with the weak topology.

\begin{prop}[Identification of the constrained path measure]\label{prop:identifiability}
Assume \emph{(B1)} and suppose $\tilde{\mathcal D}$ is $\mathcal S$-characteristic on a set $\mathcal S\subset\mathcal P(\mathcal Z)$ containing $\mu$ and every $P^\nu$ under consideration.
Then the following hold:
\begin{enumerate}
\item[\emph{(i)}] $\rho|_{\mathcal{S}\times\mathcal{S}}$ is a metric, and the relaxed admissible family $\mathcal{V}_{\rho, 0}$ contains at most one weak admissible system up to path-measure equivalence. That is, $\nu\in\mathcal{V}_{\rho,0}$ implies $P^\nu = \mu$.
\item[\emph{(ii)}] In particular, if $\mu\in\mathcal{Q}$, that is, $\mu = P^{\nu_0}$ for some $\nu_0\in\mathcal{V}$, then $\nu_0$ is the unique element of $\mathcal{V}_{\rho, 0}$ up to path-measure equivalence, and the hard-constrained forward problem $J^*_0$ is attained at $\nu_0$,
\[
J^*_0 = J(\nu_0; f_0, g_0).
\]
\item[\emph{(iii)}] If $\mu\in\mathcal Q$ and, in addition, \textup{(C1)} holds, then the strong duality
\[
J(\nu_0; f_0, g_0) = \sup_{\substack{\lambda > 0\\ (f,g)\in\tilde{\mathcal{D}}}} \left\{ J^*(f_0+\lambda f, g_0+\lambda g) - \lambda\, \mathbb{E}^\mu\!\left[\int_0^T f\, dt + g\right]\right\}
\]
holds; attainment of the displayed supremum is not required for the equality.
\end{enumerate}
\end{prop}
\begin{proof}
(i). If $\nu\in\mathcal{V}_{\rho,0}$, then $\rho(P^\nu, \mu) = 0$, so by the characteristic property, $P^\nu = \mu$.
(ii). If $\mu = P^{\nu_0}$, then $\nu_0\in\mathcal{V}_{\rho, 0}$ by definition, and by (i), every other element of $\mathcal{V}_{\rho, 0}$ has the same path measure as $\nu_0$.
Hence $J^*_0 = \inf_{\nu\in\mathcal{V}_{\rho, 0}} J(\nu; f_0, g_0) = J(\nu_0; f_0, g_0)$.
(iii). Denote the right-hand side of the asserted equality by $D$.
Corollary~\ref{cor:lagrangian-duality} gives
\[
 D=\lim_{\varepsilon\searrow0}J_\varepsilon^*.
\]
Since $\mathcal V_{\rho,0}\subset\mathcal V_{\rho,\varepsilon}$, part (ii)
implies $D\le J_0^*=J(\nu_0;f_0,g_0)$.

For the reverse inequality, first note that $P\mapsto\rho(P,\mu)$ is weakly
lower semicontinuous.  Indeed, for every $(f,g)\in\tilde{\mathcal D}$, the
bounded functional
\[
 \ell_{f,g}(\eta,u):=\int_0^T f(t,\eta_{[0,t]},u_t)\,dt+g(\eta)
\]
is continuous on $\mathcal Z=\mathcal X\times\mathbb U$ equipped with the
product of the uniform topology on $\mathcal X$ and the strong $L^2$ topology
on $\mathbb U$.  Indeed, if $(\eta^n,u^n)\to(\eta,u)$, every subsequence has a
further subsequence along which $u^n\to u$ almost everywhere.  Continuity of
$f$, uniform convergence of $\eta^n$, and the bounded convergence theorem then give
$\ell_{f,g}(\eta^n,u^n)\to\ell_{f,g}(\eta,u)$ along that further subsequence.
If the full sequence failed to converge, a subsequence staying a fixed
positive distance from the proposed limit would contradict this conclusion.
Thus $\ell_{f,g}\in C_b(\mathcal Z)$.  By the definition of weak convergence
of probability measures, $P\mapsto\mathbb E^P[\ell_{f,g}]$ is weakly
continuous.  The supremum representation \eqref{eq:rho-IPM} therefore makes
$\rho(\cdot,\mu)$ weakly lower semicontinuous.

Choose $\varepsilon_n\searrow0$ and
$\nu_n\in\mathcal V_{\rho,\varepsilon_n}$ such that
\[
 J(\nu_n;f_0,g_0)\le J_{\varepsilon_n}^*+1/n.
\]
Because $J_{\varepsilon_n}^*\le J_0^*$, condition \textup{(C1)} yields, along
a subsequence, $P^{\nu_n}\Rightarrow P\in\mathcal Q$.  Lower semicontinuity of
$\rho$ gives $\rho(P,\mu)=0$, while lower semicontinuity of the base cost gives
\[
 J_0^*\le J(P;f_0,g_0)
 \le\liminf_nJ(\nu_n;f_0,g_0)
 =\lim_{\varepsilon\searrow0}J_\varepsilon^*=D.
\]
This proves the reverse inequality and hence the claim.
\end{proof}

We record three measure-separation facts for path-space test classes.

\begin{prop}[Characteristic test classes]\label{prop:char-examples}
\begin{enumerate}
\item[\rm (i)] Suppose the kernel $K$ in Example~{\rm\ref{ex:signature-MMD}} is characteristic on $\mathcal P(\mathcal X)$. Then equality of the expectations of all its test functions under the state-path marginals $\tilde P=P\circ X^{-1}$ and $\tilde Q=Q\circ X^{-1}$ implies $\tilde P=\tilde Q$.  Equality of all test expectations determines the full joint state--control law only if the kernel and its tests are defined on $\mathcal Z$ and the kernel is characteristic on $\mathcal P(\mathcal Z)$.
\item[\rm (ii)] Let $\{t_i\}_{i\ge1}\subset[0,T]$ be dense.  Suppose that $P$ and $Q$ give the same expectation to every pair $(f,g)$ such that $f=0$ and $g(\eta)=\varphi(\eta_{t_{i_1}},\ldots,\eta_{t_{i_m}})$ for some $m\ge1$, indices $i_1,\ldots,i_m$, and $\varphi:(\mathbb R^d)^m\to\mathbb R$ with $\|\varphi\|_{BL}\le1$.  Then their state-path marginals $P\circ X^{-1}$ and $Q\circ X^{-1}$ are equal.
\item[\rm (iii)] The neural-network class of Example~\textup{\ref{ex:neural-net}} lies in the span of finitely many fixed features and is not characteristic on $\mathcal P(\mathcal Z)$: two distinct path measures can give the same expectation to every test in the class.
\end{enumerate}
\end{prop}

\begin{proof}
For (i), the reproducing-kernel representation gives equality of the relevant kernel mean embeddings, and characteristicness gives equality on the space on which the kernel is defined.  State-only tests cannot identify the conditional law of $u$ given $X$.
For (ii), the cylinder tests determine every finite-dimensional joint distribution on the dense time set; continuity of the coordinate paths then determines the state-path law by the standard cylinder-set argument on $C([0,T];\mathbb R^d)$ \cite[Chapter~2]{bil:1999}.
For (iii), let $h_1,\ldots,h_M$ span the tested functionals on $\mathcal Z$.
Choose $M+2$ distinct points $z_1,\ldots,z_{M+2}\in\mathcal Z$.  The vectors
$(1,h_1(z_k),\ldots,h_M(z_k))\in\mathbb R^{M+1}$ are linearly dependent, so
there are coefficients $c_k$, not all zero, with
$\sum_k c_k=\sum_k c_kh_j(z_k)=0$ for every $j$.
Writing $c_k^+=\max(c_k,0)$ and $c_k^-=\max(-c_k,0)$, let
$A:=\sum_kc_k^+=\sum_kc_k^->0$ and set
\[
 P:=A^{-1}\sum_kc_k^+\delta_{z_k},\qquad
 Q:=A^{-1}\sum_kc_k^-\delta_{z_k}.
\]
Then $P\ne Q$, but $\mathbb E^P[h_j]=\mathbb E^Q[h_j]$ for every $j$, and
hence the expectation of every test in the class agrees under $P$ and $Q$.
\end{proof}

\paragraph{Stability: $\Gamma$-convergence and linear convergence rate.}
Theorem~\ref{thm:duality} and Corollary~\ref{cor:lagrangian-duality} characterize the inverse-problem value $V^*$ via the limit $\lim_{\varepsilon\searrow 0} J^*_\varepsilon$ of relaxed forward-control values.
We strengthen this characterization in two ways.
First, a $\Gamma$-convergence statement systematizes the convergence of values, and hence of approximate minimizers.
Second, we obtain a quantitative linear rate of convergence in $\varepsilon$.

For $\varepsilon\ge 0$, define $F_\varepsilon : \mathcal{P}(\mathcal{Z})\to\mathbb{R}\cup\{+\infty\}$ by
\[
F_\varepsilon(P) = \begin{cases}
\mathbb{E}^P\!\left[\int_0^T f_0\,dt + g_0\right], & P\in\mathcal{Q}\ \text{and}\ \rho(P,\mu)\le\varepsilon, \\
+\infty, & \text{otherwise}.
\end{cases}
\]
Then $\inf_{P\in\mathcal{P}(\mathcal{Z})} F_\varepsilon(P) = J^*_\varepsilon$, and the constrained set $\{P : F_\varepsilon(P) < \infty\}$ is $\mathcal{Q}_\varepsilon := \mathcal{Q}\cap\{P : \rho(P,\mu)\le\varepsilon\}$.
\begin{prop}[$\Gamma$-convergence]\label{prop:gamma-conv}
Assume \textup{(B1), (C1)}, and $J^*_0<\infty$.
Then $F_\varepsilon$ $\Gamma$-converges to $F_0$ in the weak topology of $\mathcal P(\mathcal Z)$ as $\varepsilon\searrow0$.
In particular,
\begin{equation}
\label{eq:gamma-conv-values}
\lim_{\varepsilon\searrow 0} J^*_\varepsilon = J^*_0.
\end{equation}
For any $\varepsilon_n\searrow0$, $\delta_n\searrow0$, and
$\nu_n\in\mathcal V_{\rho,\varepsilon_n}$ satisfying
$J(\nu_n;f_0,g_0)\le J^*_{\varepsilon_n}+\delta_n$, the laws $P^{\nu_n}$
admit a weakly convergent subsequence with limit $P^*\in\mathcal Q_0$ and
$J(P^*;f_0,g_0)=J^*_0$.
\end{prop}

\begin{proof}
For the $\Gamma$-liminf inequality, take $P_\varepsilon\Rightarrow P$ with bounded \(F_\varepsilon(P_\varepsilon)\).  Then $P_\varepsilon\in\mathcal Q$, \(\rho(P_\varepsilon,\mu)\le\varepsilon\), and (C1) gives $P\in\mathcal Q$ and lower semicontinuity of the base cost.  By (B1) and the argument in the proof of Proposition~\ref{prop:identifiability}, each test-integral map is weakly continuous on $\mathcal P(\mathcal Z)$.  Thus the supremum representation of $\rho$ gives \(\rho(P,\mu)\le\liminf_\varepsilon\rho(P_\varepsilon,\mu)=0\), hence \(F_0(P)\le\liminf_\varepsilon F_\varepsilon(P_\varepsilon)\).  If \(F_0(P)<\infty\), the constant sequence \(P_\varepsilon=P\) is a recovery sequence.  Finally, (C1) supplies equi-coercivity on value sublevels, so the fundamental theorem of $\Gamma$-convergence gives convergence of infima \cite[Theorem~1.21]{bra:2002}.  For the stated $\nu_n$, we have $J(\nu_n;f_0,g_0)\le J^*_0+\delta_n$, so (C1) yields a convergent subsequence; the $\Gamma$-liminf inequality and convergence of the infima identify its limit as a minimizer of $F_0$.
\end{proof}

\begin{rem}[Weak-energy topology]\label{rem:weak-energy-stability}
Proposition~\ref{prop:gamma-conv} also holds on $\mathcal P(\mathcal Z_w)$ if the three clauses of \textup{(C1)} hold with $\mathcal Z_w$ in place of $\mathcal Z$ and $\rho(\cdot,\mu)$ is lower semicontinuous on the corresponding value-sublevel closures.  These are precisely the compactness and closed-constraint properties used in the $\Gamma$-liminf argument; the recovery sequence is unchanged.  Continuity of each test-integral map suffices for the latter lower semicontinuity, but \textup{(B1)} alone does not imply it for the weak $L^2$ topology.  In Proposition~\ref{prop:path-average-verification}, the tests depend only on the state path and their integral maps are continuous on $\mathcal P(\mathcal Z_w)$, so this weak-energy version applies.  The conclusion of Proposition~\ref{prop:identifiability}\,\textup{(iii)} likewise holds in the weak-energy topology when its other hypotheses hold.
\end{rem}

Proposition~\ref{prop:gamma-conv} systematizes the zero-relaxation limit used in the proof of Corollary~\ref{cor:tt-recovery}.

We now turn to the quantitative rate of convergence.

\begin{prop}[Linear convergence rate]\label{prop:rate}
Assume the hypotheses of Proposition~\textup{\ref{prop:gamma-conv}}, and suppose there exists $\lambda^*\in[0,\infty)$ such that
\begin{equation}
\label{eq:dual-attained}
J^*_0 = D(\lambda^*), \quad D(\lambda) := \inf_{\nu \in \mathcal{V}} \big\{J(\nu; f_0, g_0) + \lambda\, \rho(P^\nu, \mu)\big\}.
\end{equation}
Then for every $\varepsilon \ge 0$,
\begin{equation}
\label{eq:linear-rate}
0 \le J^*_0 - J^*_\varepsilon \le \lambda^*\,\varepsilon.
\end{equation}
\end{prop}

\begin{proof}
The lower bound $J^*_\varepsilon\le J^*_0$ is immediate from $\mathcal{V}_{\rho,0}\subset\mathcal{V}_{\rho,\varepsilon}$.

For the upper bound, observe that for any $\nu \in \mathcal{V}_{\rho,\varepsilon}$, $\rho(P^\nu,\mu)\le\varepsilon$, hence
\[
J(\nu; f_0, g_0) + \lambda^*\rho(P^\nu, \mu) \le J(\nu; f_0, g_0) + \lambda^*\varepsilon.
\]
Taking the infimum over $\nu\in\mathcal{V}_{\rho,\varepsilon}\subset\mathcal{V}$ and using \eqref{eq:dual-attained}, we have
\[
J^*_0 = \inf_{\nu\in\mathcal{V}}\{J + \lambda^*\rho\}
\;\le\; \inf_{\nu\in\mathcal{V}_{\rho,\varepsilon}}\{J + \lambda^*\rho\}
\;\le\; J^*_\varepsilon + \lambda^*\varepsilon.
\]
\end{proof}

\begin{rem}[Role of dual attainment]\label{rem:lambda-finite}
The finite multiplier in Proposition~\ref{prop:rate} is a constraint
qualification and is not automatic.  Without dual attainment,
Proposition~\ref{prop:gamma-conv} still gives
\(J^*_\varepsilon\to J^*_0\), but no linear rate follows without an additional
modulus or calmness condition.
\end{rem}

Taken together, Propositions~\ref{prop:existence-inverse}, \ref{prop:identifiability}, \ref{prop:char-examples}, \ref{prop:gamma-conv}, and \ref{prop:rate} give a conditional well-posedness framework: existence for compact inverse classes, separation of the constrained path measure by characteristic tests, and stability under (C1).
Uniqueness of the latent cost remains a distinct model-identifiability question and is obtained only when an injectivity argument such as Example~\ref{ex:path-LQ} or the hypotheses of \cite{nak:2023} are available.

%%%

\section*{Conclusion}\label{sec:4}

We have extended the variational framework of \cite{nak:2025} to causal
path costs and observed state--control path laws under the weak formulation.
Convexity of weak admissible laws yields the causal-IPM duality without the
pointwise optimal-control existence assumption of the strong formulation.
The principal new specialization prescribes the law of a path statistic
$F(X)$ and gives both a dual formula and a causal, generally non-Markov,
feedback for the corresponding Schr\"odinger bridge.  For a non-Gaussian
path-average target, Proposition~\ref{prop:path-average-verification} verifies
compactness, dual attainment, and feedback regularity simultaneously and
computes a finite exact-penalty multiplier.  This model demonstrates content
beyond marginal-flow and finite-marginal constraints; the classical formulas
are recovered only as consistency checks.

The framework also separates inverse-minimizer existence, identification of
the constrained path measure, and stability of relaxed values.  In particular,
measure separation is not conflated with uniqueness of the latent cost, which
still requires a model-specific injectivity argument.  Thus the paper extends
the program of \cite{nak:2023,nak:2025} while retaining explicit hypotheses for
each component of well-posedness.

Natural extensions include statistical analysis of empirical inverse values
via adapted convergence rates \cite{bbw:2022,hou:2024}, sublinear relaxation
rates without dual attainment, mean-field path-law costs, and a dynamic
programming characterization of $J^*_\varepsilon$ by path-dependent HJB
equations.

%%%

\subsection*{Acknowledgements}

This study is supported by JSPS KAKENHI Grant Number JP24K06861.

\noindent\textit{AI use.} The author used OpenAI Codex to suggest clearer and shorter wording, check notation, definitions, citations, and bibliographic information, assist in checking and refining mathematical arguments and numerical code, and perform LaTeX and compilation checks. The author reviewed and approved all claims, proofs, references, code, and final wording and assumes responsibility for all content.

%\nocite{*}
\newcommand{\noop}[1]{}

\end{document}